\documentclass{amsart}

\usepackage{amsmath,amssymb,amsthm}
\usepackage{mathtools}
\usepackage[hidelinks]{hyperref}
\usepackage{orcidlink}

\DeclareMathOperator{\Sp}{Sp}
\DeclareMathOperator{\SU}{SU}
\DeclareMathOperator{\U}{U}
\DeclareMathOperator{\Spin}{Spin}
\DeclareMathOperator{\Ad}{Ad}
\DeclareMathOperator{\ad}{ad}
\DeclareMathOperator{\re}{Re}
\DeclareMathOperator{\tr}{tr}
\DeclareMathOperator{\Stab}{Stab}
\DeclareMathOperator{\Aut}{Aut}
\DeclareMathOperator{\diag}{diag}
\DeclareMathOperator{\Exp}{Exp}

\newcommand{\HH}{\mathbb{H}}
\newcommand{\CC}{\mathbb{C}}
\newcommand{\RR}{\mathbb{R}}
\newcommand{\ZZ}{\mathbb{Z}}
\newcommand{\HP}{\mathbb{HP}}
\newcommand{\CP}{\mathbb{CP}}
\newcommand{\g}{\mathfrak{g}}
\newcommand{\spn}{\mathfrak{sp}}
\newcommand{\su}{\mathfrak{su}}
\newcommand{\uu}{\mathfrak{u}}
\newcommand{\ip}[2]{\langle #1,#2\rangle}
\newcommand{\ipbi}[2]{\langle #1,#2\rangle_{\mathrm{bi}}}
\newcommand{\opnorm}[1]{\lVert #1\rVert_{\mathrm{op}}}

\theoremstyle{plain}
\newtheorem{theorem}{Theorem}[section]
\newtheorem{proposition}[theorem]{Proposition}
\newtheorem{lemma}[theorem]{Lemma}
\newtheorem{corollary}[theorem]{Corollary}
\theoremstyle{definition}

\newtheorem{remark}[theorem]{Remark}
\newtheorem{externalfact}[theorem]{Theorem (Ochiai--Takahashi)}
\newtheorem{standardfact}[theorem]{Standard Fact}

\begin{document}

\title[Counterexamples to the Homogeneity Conjecture]
{Infinite Families of Counterexamples to the Homogeneity Conjecture on
	$\Sp(n)$ and $\SU(2k)$}

\author[An Ky Nguyen]{An Ky Nguyen \orcidlink{0009-0001-8929-7060}}
\address{Department of Mathematical and Physical Sciences, La Trobe University, Melbourne, Victoria, 3086, Australia}
\email{AnKy.Nguyen@latrobe.edu.au}


\begin{abstract}
An isometry of a Riemannian manifold is a Clifford-Wolf translation if its displacement function is constant. Wolf's Homogeneity Conjecture asserted that a quotient of a connected, simply connected, homogeneous Riemannian manifold by a discontinuous group of Clifford-Wolf translations is again homogeneous; Xu and Deng recently disproved it by an example on $\Sp(2)$. We construct infinite families of counterexamples on two classical groups. For every $n\geq2$, every integer $N\geq3$, and every unit vector $x_0\in\HH^n$ we produce a one-parameter family of left-invariant metrics on $\Sp(n)$ and a cyclic group $\Gamma\cong\ZZ_N$ of left translations such that: for all parameters sufficiently close to the bi-invariant value, with a threshold depending only on $n$ and $N$, every element of $\Gamma$ is a Clifford-Wolf translation, while the quotient is non-homogeneous for every non-bi-invariant parameter. An analogous result holds on $\SU(2k)$ for every $k\geq2$. The proof rests on a constant-length Killing-field identity, a persistence theorem for globally minimizing geodesics under deformation of a bi-invariant metric that is uniform in the deformation parameter, and an exact computation of the identity component of the relevant centralizing isometry group. We also determine the deficiency of the centralizing orbit exactly, in terms of the singular values attached to $x_0$ in the symplectic case and the position of $x_0$ relative to the two eigenspaces of the distinguished element in the unitary case.
\end{abstract}

\maketitle

\section{Introduction}\label{sec:intro}

Let $(M,ds^2)$ be a connected Riemannian manifold with distance function $d$. An isometry $\rho$ of $(M,ds^2)$ is a \emph{Clifford-Wolf translation} (CW-translation), equivalently an \emph{isometry of constant displacement}, if $x\mapsto d(x,\rho(x))$ is constant on $M$.

If $\Gamma$ is a discontinuous group of fixed-point-free isometries of $M$ and the Riemannian quotient $\Gamma\backslash M$ is homogeneous, then every $\gamma\in\Gamma$ is a CW-translation: the identity component of the isometry group of the quotient lifts to a connected transitive group of isometries of $M$ centralizing $\Gamma$, and the displacement function is constant along the orbits of any centralizing transitive group. This observation goes back to Wolf \cite{Wolf1960,Wolf2011}; both steps are proved below in the generality we need (Lemma~\ref{lem:centralizercriterion} and Proposition~\ref{prop:lifting}). Wolf conjectured the converse.

\medskip
\noindent\textbf{Homogeneity Conjecture.} \emph{Let $M$ be a connected, simply connected homogeneous Riemannian manifold and $\Gamma$ a discontinuous group of isometries of $M$ acting freely, so that $\pi\colon M\to M'=\Gamma\backslash M$ is a Riemannian covering. If every element of $\Gamma$ is a CW-translation, then $M'$ is homogeneous.}
\medskip

The conjecture was confirmed by Wolf for spaces of constant curvature \cite{Wolf1960,Wolf1961}, for locally symmetric spaces \cite{Wolf1962} (see also Freudenthal \cite{Freudenthal} and Ozols \cite{Ozols}), for manifolds of negative curvature \cite{Wolf1964}, and more recently for further classes of homogeneous spaces \cite{Wolf2017,Wolf2025}. It was disproved by Xu and Deng \cite{XuDeng}, who constructed on $\Sp(2)$ a left-invariant metric and a finite cyclic group of left translations whose elements have constant displacement although the quotient is not homogeneous.

The purpose of this paper is to show that the phenomenon is not exceptional: it occurs in every rank of two classical families, for cyclic groups of every order $N\geq3$, and for an arbitrary choice of the vector defining the deformation.

Throughout, $\HH$ denotes the quaternions and $\HH^n$ is a right $\HH$-module, so that $\Sp(n)$ acts on the left. For a unit vector $x_0\in\HH^n$, set
\[
B_{x_0}(u,w)=\re\bigl(\overline{(ux_0)}^{\,t}(wx_0)\bigr),
\qquad
Q_{x_0}(u)=B_{x_0}(u,u)=|ux_0|^2,
\]
for $u,w\in\spn(n)$; and let $\ipbi{u}{w}=\re\tr(\bar u^{\,t}w)$ denote the standard
bi-invariant form.

\begin{theorem}\label{thm:main}
Let $n\geq2$, let $N\geq3$ be an integer, and let $x_0\in\HH^n$ be a unit vector. On $\spn(n)$ define
\[
\ip{u}{w}_s=\ipbi{u}{w}+(s-1)B_{x_0}(u,w),\qquad s>0,
\]
and let $\ip{\cdot}{\cdot}_s$ also denote the induced left-invariant metric on $\Sp(n)$. Put $v=iI_n\in\spn(n)$ and
\[
\Gamma_{n,N}=\bigl\langle \exp(\tfrac{2\pi}{N}v)\bigr\rangle=\bigl\langle e^{2\pi i/N}I_n\bigr\rangle\cong\ZZ_N,
\]
acting on $\Sp(n)$ by left translations. Then:
\begin{enumerate}
\item $\ip{\cdot}{\cdot}_s$ is an inner product for every $s>0$, and it is bi-invariant if and only if $s=1$;
\item the action of $\Gamma_{n,N}$ is free and properly discontinuous, and $\Sp(n)\to\Gamma_{n,N}\backslash\Sp(n)$ is a Riemannian covering;
\item there is $\varepsilon(n,N)>0$, independent of $x_0$, such that for every $s$ with $|s-1|<\varepsilon(n,N)$ each element of $\Gamma_{n,N}$ acts on $(\Sp(n),\ip{\cdot}{\cdot}_s)$ as a CW-translation;
\item for every $s\neq1$, the quotient $\Gamma_{n,N}\backslash(\Sp(n),\ip{\cdot}{\cdot}_s)$ is not homogeneous.
\end{enumerate}
In particular, for every $s\neq1$ with $|s-1|<\varepsilon(n,N)$, the pair $\bigl((\Sp(n),\ip{\cdot}{\cdot}_s),\Gamma_{n,N}\bigr)$ is a counterexample to the Homogeneity Conjecture.
\end{theorem}

\begin{theorem}\label{thm:mainSU}
Let $k\geq2$, let $N\geq3$ be an integer, and let $x_0\in\CC^{2k}$ be a unit vector. On $\su(2k)$ define $\ip{u}{w}_s=\ipbi{u}{w}+(s-1)B_{x_0}(u,w)$ with $B_{x_0}(u,w)=\re\bigl(\overline{(ux_0)}^{\,t}(wx_0)\bigr)$, put $v=i\diag(I_k,-I_k)\in\su(2k)$ and $\Gamma_{k,N}=\langle\exp(\tfrac{2\pi}{N}v)\rangle\cong\ZZ_N$. Then conclusions (1)--(4) of Theorem~\ref{thm:main} hold verbatim, with $\varepsilon(k,N)>0$ independent of $x_0$.
\end{theorem}

\subsection*{Method}
The proof uses the following three ingredients.

First, an algebraic identity. The element $v$ satisfies $v^2=-I$, hence so does every $w\in\Ad(G)v$; combined with skew-Hermitian symmetry this forces
\[
Q_{x_0}(w)=-\bar x_0^{\,t}w^2x_0=|x_0|^2=1
\qquad\text{for every unit }x_0\text{ and every }w\in\Ad(G)v .
\]
Consequently $\ip{w}{w}_s$ is independent of $w\in\Ad(G)v$: the right-invariant Killing field generated by $v$ has constant length for \emph{every} $s$ and \emph{every} $x_0$ simultaneously. This is what allows the deformation vector $x_0$ to be arbitrary, and it replaces any appeal to a classification of constant-length Killing fields.

Second, a persistence theorem (Theorem~\ref{thm:persistence}). Constant length makes $t\mapsto\exp(tv)$ a geodesic for every $s$; what must persist under deformation is \emph{global} minimality. We prove a statement that is uniform over a compact parameter manifold of deformations -- here the unit sphere of $x_0$'s -- and this uniformity is exactly what produces a threshold $\varepsilon$ independent of $x_0$.

Third, an exact determination of the identity component of the isometry group of a
left-invariant metric on a compact connected Lie group with simple Lie algebra
(Corollary~\ref{cor:I0}), which reduces non-homogeneity of the quotient to a dimension count (Proposition~\ref{prop:criterion}). The only external input in the paper is the theorem of Ochiai--Takahashi quoted as Theorem~\ref{ext:OT}; everything else is proved here or is standard.

\subsection*{Relation to \texorpdfstring{\cite{XuDeng}}{[XuDeng]}}
Our construction and proofs are logically independent of \cite{XuDeng}: no result of that paper is used. The metric of \cite{XuDeng} on $\Sp(2)$ is inherited from a left-invariant metric on $\Spin(7)$ through the inclusion $\Sp(2)\subset\Spin(7)$, whereas the metrics considered here are the perturbations $\ipbi{\cdot}{\cdot}+(s-1)B_{x_0}$ attached to a unit vector $x_0$; the perturbation $B_{x_0}$ is the quadratic form determined by the rank-one quaternionic projection $x_0\bar x_0^{\,t}$ onto the line $x_0\HH$. Xu and Deng also observe that non-trivial right-invariant Killing fields of constant length exist on $\SU(2m)$ and $\Spin(2m)$; the present paper carries that observation through, in the unitary case, to explicit metrics, explicit cyclic groups of every prescribed order $N\geq3$, a threshold uniform in $x_0$, and a proof of non-homogeneity for every $s\neq1$ and every rank. More recently, Yan and Zhang \cite{YanZhang2026}
constructed counterexamples on compact normal homogeneous
spaces using Clifford--Wolf subgroups of order two.
Their constructions are different from those presented here.

\subsection*{Organisation}
Section~\ref{sec:notation} fixes conventions and records the uniqueness of invariant bilinear forms. Section~\ref{sec:background} collects the background on constant-length Killing fields and on the isometry group of a left-invariant metric. Section~\ref{sec:criteria} contains the lifting theorem and the non-homogeneity criterion. Section~\ref{sec:persistence} contains the persistence theorem. Sections~\ref{sec:spn} and~\ref{sec:su} prove Theorems~\ref{thm:main} and~\ref{thm:mainSU}. Section~\ref{sec:orbits} computes the deficiency exactly; it is independent of the proofs of the main theorems.

\subsection*{Acknowledgements}

The original manuscript was completed in July 2026 and subsequently
underwent a thorough review by Professor Yuri Nikolayevsky prior to
its public release. The author is sincerely grateful to him for his
careful reading, valuable comments, and suggestions.
No artificial intelligence tools were used in the development of
the mathematical results, their proofs, or the preparation of
the original manuscript.

\section{Notation and conventions}\label{sec:notation}

\subsection{Quaternions}
We write $\HH=\RR\oplus\RR i\oplus\RR j\oplus\RR k$ with $i^2=j^2=k^2=ijk=-1$, so that $ji=-ij$ and, for $z\in\CC=\RR\oplus\RR i$,
\[
jz=\bar z\,j .
\]
Every quaternion is uniquely $z+wj$ with $z,w\in\CC$. We regard $\HH^n$ as a \emph{right} $\HH$-module of column vectors, with Hermitian form $\bar x^{\,t}y$ and norm $|x|^2=\bar x^{\,t}x$. Quaternionic matrices act on the left, and left multiplication is right $\HH$-linear. For $x\neq0$, $x\HH$ denotes the quaternionic line through $x$, a point of $\HP^{n-1}$, and $\dim_\RR\HP^{n-1}=4n-4$.

\subsection{Groups}
$\Sp(n)=\{g\in\HH^{n\times n}:\bar g^{\,t}g=I_n\}$ is compact, connected and simply connected, with Lie algebra $\spn(n)=\{u:\bar u^{\,t}=-u\}$ of dimension $n(2n+1)=2n^2+n$; it acts transitively on $\HP^{n-1}$. Similarly $\SU(m)$ is compact, connected and simply connected, $\dim\SU(m)=m^2-1$, and it acts transitively on $\CP^{m-1}$, of real dimension $2m-2$. We use $\U(0)=\{e\}$.

We embed $\Sp(n)\subset\U(2n)$ by the map $\iota$ replacing each quaternionic entry $z+wj$ ($z,w\in\CC$) by $\begin{psmallmatrix}z&w\\-\bar w&\bar z\end{psmallmatrix}$. Then $\iota$ is an injective homomorphism of real Lie groups, and
\begin{equation}\label{eq:iotatrace}
\re\tr_\CC\bigl(\overline{\iota u}^{\,t}\,\iota w\bigr)=2\,\re\tr_\HH(\bar u^{\,t}w)\qquad(u,w\in\spn(n)).
\end{equation}
For $G\subseteq\U(m)$ we write $\opnorm{\cdot}$ for the operator norm on $\CC^m$; for $\Sp(n)$ this means $\opnorm{u}:=\opnorm{\iota u}$.

\subsection{Translations, adjoint action, invariant forms}
For $g\in G$ put $\ell(g)\colon x\mapsto gx$ and $r(g)\colon x\mapsto xg^{-1}$. Both $\ell$ and $r$ are homomorphisms into $\mathrm{Diff}(G)$ with commuting images. The adjoint action is $\Ad(g)u=gug^{-1}$, and $c_g(x)=gxg^{-1}$. A left-invariant metric on $G$ is determined by an inner product $\ip{\cdot}{\cdot}$ on $\g=T_eG$, and it is bi-invariant if and only if $\ip{\cdot}{\cdot}$ is $\Ad(G)$-invariant. On $\spn(n)$ and $\su(m)$ the form
\[
\ipbi{u}{w}=\re\tr(\bar u^{\,t}w)
\]
is $\Ad$-invariant and positive definite. We denote by $I(M,ds^2)$ the isometry group and by $I_0(M,ds^2)$ its identity component.

\begin{lemma}\label{lem:invform}
Let $\g$ be a real simple Lie algebra carrying an $\Ad$-invariant positive-definite inner product $\ipbi{\cdot}{\cdot}$ (for instance $\g=\spn(n)$, $n\geq1$, or $\g=\su(m)$, $m\geq2$, with the form above). Then every $\ad$-invariant symmetric bilinear form $B$ on $\g$ is a real multiple of $\ipbi{\cdot}{\cdot}$. The same conclusion holds for every $\Ad(G)$-invariant symmetric bilinear form when $G$ is a connected Lie group with Lie algebra $\g$.
\end{lemma}

\begin{proof}
Write $B(u,w)=\ipbi{Au}{w}$ for a unique $\RR$-linear $A\colon\g\to\g$. Since $B$ and $\ipbi{\cdot}{\cdot}$ are symmetric,
\[
\ipbi{Au}{w}=B(u,w)=B(w,u)=\ipbi{Aw}{u}=\ipbi{u}{Aw},
\]
so $A$ is self-adjoint with respect to $\ipbi{\cdot}{\cdot}$. Both forms are $\ad$-invariant, i.e.\ $B(\ad(x)u,w)+B(u,\ad(x)w)=0$ and likewise for $\ipbi{\cdot}{\cdot}$; hence, for all $x,u,w$,
\begin{align*}
\ipbi{A\,\ad(x)u}{w}
&=B(\ad(x)u,w)=-B(u,\ad(x)w)\\
&=-\ipbi{Au}{\ad(x)w}=\ipbi{\ad(x)Au}{w},
\end{align*}
so $A$ commutes with $\ad(x)$ for every $x\in\g$.

Because $\ipbi{\cdot}{\cdot}$ is \emph{positive definite}, the spectral theorem for self-adjoint operators on a real inner-product space applies: $\g$ is the orthogonal direct sum of the real eigenspaces of $A$. Each eigenspace is invariant under every $\ad(x)$, hence is an ideal of $\g$. Simplicity forces a single eigenvalue, so $A=\lambda\,\mathrm{id}$ and $B=\lambda\ipbi{\cdot}{\cdot}$.

Finally, if $G$ is connected and $B$ is $\Ad(G)$-invariant, then differentiating the
function
\[
t\longmapsto B\bigl(\Ad(\exp tx)u,\ \Ad(\exp tx)w\bigr)
\]
at $t=0$ shows that $B$ is $\ad$-invariant, so the above applies.
\end{proof}

\begin{remark}
Positive definiteness cannot be dropped. The real simple Lie algebra $\mathfrak{sl}(2,\CC)_\RR$ carries a two-dimensional space of $\ad$-invariant symmetric bilinear forms, spanned by the real and the imaginary part of its complex Killing form; it admits no invariant positive-definite form.
\end{remark}

\section{Constant-length Killing fields and the isometry group}\label{sec:background}

\subsection{Constant-length Killing fields}

\begin{lemma}\label{lem:CK}
Let $(M,ds^2)$ be a Riemannian manifold and $X$ a Killing field with $|X|$ constant. Then every integral curve of $X$ is a geodesic, parametrized proportionally to arclength with speed $|X|$.
\end{lemma}

\begin{proof}
For a Killing field, $Y\mapsto\nabla_YX$ is skew-symmetric: $ds^2(\nabla_YX,Z)=-ds^2(\nabla_ZX,Y)$. Hence
\[
ds^2(\nabla_XX,Y)=-ds^2(\nabla_YX,X)=-\tfrac12\,Y\bigl(|X|^2\bigr)=0
\]
for every $Y$, so $\nabla_XX=0$.
\end{proof}

\begin{lemma}\label{lem:CKgeodesic}
Let $G$ be a Lie group with a left-invariant metric determined by $\ip{\cdot}{\cdot}$ on $\g$, and let $v\in\g$ satisfy
\begin{equation}\label{eq:constlength}
\ip{\Ad(g)v}{\Ad(g)v}=\ip{v}{v}=:\lambda^2\qquad\text{for all }g\in G .
\end{equation}
Then for every $u\in\mathcal O:=\Ad(G)v$ and every $x\in G$ the curve $t\mapsto\exp(tu)\,x$ is a geodesic of speed $\lambda$. In particular $t\mapsto\exp(tu)$ is a geodesic through $e$ with initial velocity $u$ and speed $\lambda$.
\end{lemma}

\begin{proof}
For $u\in\g$ let $X_u$ be the right-invariant vector field with $X_u(e)=u$. Its flow is $x\mapsto\exp(tu)x$, a family of left translations, hence of isometries; so $X_u$ is a Killing field, and its integral curves are $t\mapsto\exp(tu)x$. From $\exp(tu)x=x\exp\bigl(t\Ad(x^{-1})u\bigr)$ we read off the left-trivialized value $X_u(x)=\Ad(x^{-1})u$, so
\[
|X_u(x)|^2=\ip{\Ad(x^{-1})u}{\Ad(x^{-1})u}.
\]
If $u=\Ad(h)v$ then $\Ad(x^{-1})u\in\mathcal O$ for all $x$, so \eqref{eq:constlength} gives $|X_u|\equiv\lambda$. Lemma~\ref{lem:CK} applies.
\end{proof}

\begin{lemma}\label{lem:centralizercriterion}
Let $\rho$ be an isometry of a connected Riemannian manifold $M$ whose centralizer in $I(M)$ acts transitively on $M$. Then $\rho$ is a CW-translation.
\end{lemma}

\begin{proof}
Given $x,y\in M$ choose $h$ in the centralizer with $hx=y$. Then $d(y,\rho y)=d(hx,\rho hx)=d(hx,h\rho x)=d(x,\rho x)$.
\end{proof}

\subsection{Standard facts}

We shall use the following, in the stated form.

\begin{standardfact}[Myers-Steenrod \cite{MyersSteenrod}; see also \cite{KobayashiTG}]\label{std:MS}
The isometry group $I(M,ds^2)$ of a Riemannian manifold is a Lie group acting smoothly on $M$, and it is compact if $M$ is compact.
\end{standardfact}

\begin{standardfact}[Orbit theorem; {\cite[Thms.~21.17--21.18]{LeeSM}}]\label{std:transitive}
Let a compact Lie group $H$ act smoothly on a manifold $M$ and let $p\in M$. The orbit $H\cdot p$ is a compact embedded submanifold, the orbit map $H/H_p\to H\cdot p$ is a diffeomorphism, and
\[
\dim(H\cdot p)=\dim H-\dim H_p .
\]
In particular $H\cdot p$ is open in $M$ if and only if $\dim(H\cdot p)=\dim M$.
\end{standardfact}

\begin{lemma}\label{lem:identitycomponent}
Let a compact Lie group $H$ act smoothly and transitively on a connected manifold $M$. Then the identity component $H^0$ acts transitively.
\end{lemma}

\begin{proof}
Fix $p\in M$. By Standard Fact~\ref{std:transitive} the orbit map $q\colon H\to M$, $q(h)=h\cdot p$, induces a diffeomorphism $H/H_p\to M$; in particular $q$ is a surjective submersion and hence an open map. The identity component $H^0$ is open in $H$, so $H^0\cdot p=q(H^0)$ is open in $M$. Since $H^0$ is normal in $H$, for every $h\in H$ we have $h\cdot(H^0\cdot p)=H^0\cdot(h\cdot p)$, which is therefore open as well. As $H$ is transitive, the sets $H^0\cdot(h\cdot p)$, $h\in H$, are precisely the $H^0$-orbits, they are pairwise disjoint or equal, they are open, and they cover $M$. Connectedness of $M$ leaves exactly one.
\end{proof}

\begin{standardfact}[Hopf-Rinow; {\cite[Ch.~7]{doCarmo}}]\label{std:HR}
A compact Riemannian manifold is geodesically complete, and any two points are joined by a minimizing geodesic.
\end{standardfact}

\begin{standardfact}[Smooth dependence on parameters; {\cite[Thm.~D.6]{LeeSM}}]\label{std:ODE}
Let $V$ be a smooth vector field on a manifold $\mathcal M$ depending smoothly on a parameter $p$ ranging in a manifold $P$, with all flows complete. Then the time-one flow map $(p,q)\mapsto\Phi^1_p(q)$ is smooth on $P\times\mathcal M$, and so are all of its partial derivatives.
\end{standardfact}

\begin{standardfact}[Lifting criterion; {\cite[Props.~1.33--1.34]{Hatcher}}]\label{std:lift}
Let $\pi\colon M\to M'$ be a covering with $M$ path-connected and locally path-connected, and let $f'\colon M\to M'$ be continuous with $M$ simply connected. Then $f'$ lifts to a continuous $f\colon M\to M$ with $\pi\circ f=f'$. Two lifts of the same map that agree at one point of the connected $M$ agree everywhere.
\end{standardfact}

\subsection{The isometry group of a left-invariant metric}

\begin{externalfact}\label{ext:OT}
Let $G$ be a compact connected Lie group whose Lie algebra is simple, and let $ds^2$ be a
left-invariant Riemannian metric on $G$. Then
\[
\ell(G)\ \subseteq\ I_0(G,ds^2)\ \subseteq\ \ell(G)\,r(G).
\]
\end{externalfact}

This result is due to Ochiai and Takahashi \cite{OchiaiTakahashi}; see also
\cite[Proposition~9.2]{Wolf2025}. Only the second containment is used below, and
only for $\Sp(n)$ with $n\geq2$ and $\SU(m)$ with $m\geq2$, which are compact and
connected with simple Lie algebra.

\begin{corollary}\label{cor:I0}
Let $G$ be a compact connected Lie group with simple Lie algebra, let $ds^2$ be a
left-invariant metric with inner product $\ip{\cdot}{\cdot}$ on $\g$, and let
\[
K=\{a\in G:\ \ip{\Ad(a)u}{\Ad(a)w}=\ip{u}{w}\ \ \forall u,w\in\g\},
\]
a closed subgroup with identity component $K^0$. Then
\[
I_0(G,ds^2)=\ell(G)\,r(K^0).
\]
\end{corollary}

\begin{proof}
\emph{Step 1: $r(K)$ consists of isometries.} For $a\in G$ one has $r(a)=\ell(a^{-1})\circ c_a$, since $\ell(a^{-1})c_a(x)=a^{-1}axa^{-1}=xa^{-1}$. The map $c_a$ fixes $e$, and $c_a(x\exp(t\xi))=c_a(x)\exp(t\Ad(a)\xi)$ shows that in the left trivialization the differential of $c_a$ at every point is $\Ad(a)$. Hence $c_a$ is an isometry of the left-invariant metric if and only if $\Ad(a)$ preserves $\ip{\cdot}{\cdot}$, i.e.\ $a\in K$; and then so is $r(a)$. Since $\ell(G)r(K^0)$ is the image of the connected group $G\times K^0$ under a continuous homomorphism into $I(G,ds^2)$ and contains the identity, $\ell(G)r(K^0)\subseteq I_0$.

\emph{Step 2: parametrization.} The continuous homomorphism $\mu\colon G\times K\to I(G,ds^2)$, $\mu(g_1,g_2)=\ell(g_1)r(g_2)$, has kernel $\{(z,z):z\in Z(G)\cap K\}$. Indeed, $\ell(g_1)r(g_2)=\mathrm{id}$ evaluated at $e$ gives $g_1g_2^{-1}=e$, so $g_2=g_1$; then $g_1xg_1^{-1}=x$ for all $x$, i.e.\ $g_1\in Z(G)$. Thus $(G\times K)/\ker\mu\to\ell(G)r(K)$ is a continuous bijective homomorphism of compact Hausdorff groups, hence a homeomorphism, and $\ell(G)r(K)$ is a compact subgroup of $I(G,ds^2)$.

\emph{Step 3: the component argument.} Let $\phi\in I_0$. By Theorem~\ref{ext:OT} we may write $\phi=\ell(g_1)r(g_2)$ with $g_1,g_2\in G$. Then $r(g_2)=\ell(g_1)^{-1}\phi$ is an isometry, hence so is $c_{g_2}=\ell(g_2)\circ r(g_2)$, and by Step 1 this forces $g_2\in K$. Therefore $I_0\subseteq\ell(G)r(K)$.

The subgroup $K^0\bigl(Z(G)\cap K\bigr)$ is normal in $K$ (the first factor is normal, the second is central in $K$), and the quotient is a quotient of the finite group $K/K^0$, hence finite. Using Step 2, the map
\[
\Psi\colon\ \ell(G)r(K)\longrightarrow K/\bigl(K^0(Z(G)\cap K)\bigr),\qquad
\ell(g_1)r(g_2)\longmapsto g_2 \ \mathrm{mod}\ K^0(Z(G)\cap K),
\]
is well defined (changing the representative $(g_1,g_2)$ multiplies $g_2$ by an element of $Z(G)\cap K$), is a continuous homomorphism because $\mu$ is and $r(g_2)r(h_2)=r(g_2h_2)$, and takes values in a finite group. Its restriction to the connected group $I_0$ is therefore trivial. Hence $g_2=g_2'z$ with $g_2'\in K^0$ and $z\in Z(G)\cap K$; since $r(z)=\ell(z^{-1})$ for central $z$,
\[
\phi=\ell(g_1)r(g_2'z)=\ell(g_1)\ell(z^{-1})r(g_2')=\ell(g_1z^{-1})r(g_2')\in\ell(G)r(K^0).
\]
Together with Step 1 this proves the corollary.
\end{proof}

\section{A non-homogeneity criterion}\label{sec:criteria}

\begin{proposition}\label{prop:lifting}
Let $(M,ds^2)$ be a compact, connected, simply connected Riemannian manifold and let $\Gamma\subset I(M,ds^2)$ be a finite subgroup acting freely, with Riemannian quotient $\pi\colon M\to M'=\Gamma\backslash M$. If $M'$ is homogeneous, then $Z_{I_0(M,ds^2)}(\Gamma)$ acts transitively on $M$.
\end{proposition}

\begin{proof}
Write $I=I(M,ds^2)$; it is a compact Lie group acting smoothly (Standard Fact~\ref{std:MS}). Since $\Gamma$ is finite and free, $\pi$ is a Riemannian covering and $\Gamma$ is its deck group; $M$ is the universal cover of $M'$.

\emph{(a)} Homogeneity means that $I(M')$ acts transitively on the connected $M'$; by Lemma~\ref{lem:identitycomponent} the identity component $G'=I_0(M')$ already acts transitively.

\emph{(b) Every $f'\in I(M')$ lifts to an isometry of $M$.} The map $f'\circ\pi\colon M\to M'$ is continuous and $M$ is simply connected, so by Standard Fact~\ref{std:lift} there is a continuous $f\colon M\to M$ with $\pi\circ f=f'\circ\pi$. On an evenly covered neighbourhood we may write $f=(\pi|_{U})^{-1}\circ f'\circ\pi$ with $\pi|_U$ and $\pi$ local isometries and $f'$ an isometry, so $f$ is a local isometry.

Let $f''$ be a lift of $(f')^{-1}$. Then
\[
\pi\circ(f''\circ f)=(f')^{-1}\circ\pi\circ f=(f')^{-1}\circ f'\circ\pi=\pi,
\]
so $f''\circ f$ is a lift of $\pi$ through $\pi$. Fix $x\in M$. As $\Gamma$ acts transitively on the fibre $\pi^{-1}(\pi(x))$, there is $\gamma_0\in\Gamma$ with $(f''\circ f)(x)=\gamma_0x$; since $f''\circ f$ and $\gamma_0$ are lifts of $\pi$ agreeing at $x$ and $M$ is connected, Standard Fact~\ref{std:lift} gives $f''\circ f=\gamma_0$. Replacing $f''$ by $\gamma_0^{-1}\circ f''$ (still a lift of $(f')^{-1}$, since deck transformations satisfy $\pi\circ\gamma=\pi$) we may assume $f''\circ f=\mathrm{id}$. The same argument gives $f\circ f''=\gamma_1$ for some $\gamma_1\in\Gamma$. Composing $f''\circ f=\mathrm{id}$ on the left with $f$ yields $\gamma_1\circ f=f$, so $\gamma_1$ fixes every point of the (nonempty) image of $f$; freeness gives $\gamma_1=e$. Thus $f$ and $f''$ are mutually inverse local isometries, so $f$ is a bijective local isometry, i.e.\ an isometry of $M$. Finally, $f$ normalizes $\Gamma$. Indeed, let $\gamma\in\Gamma$ and $x\in M$, and set $y=f^{-1}(x)$. Then
\[
\pi\bigl(f\gamma f^{-1}(x)\bigr)=\pi\bigl(f(\gamma y)\bigr)=f'\bigl(\pi(\gamma y)\bigr)=f'\bigl(\pi(y)\bigr)=\pi\bigl(f(y)\bigr)=\pi(x),
\]
so $f\gamma f^{-1}$ is an isometry of $M$ lifting $\pi$ through $\pi$, hence a deck transformation by the uniqueness argument above; that is, $f\gamma f^{-1}\in\Gamma$.

\emph{(c) A transitive group upstairs.} Let $N=N_I(\Gamma)$, a closed subgroup of $I$. Since $\Gamma$ is the deck group, every $h\in N$ descends to a well-defined isometry $\nu(h)$ of $M'$ determined by $\nu(h)\circ\pi=\pi\circ h$, and $\nu\colon N\to I(M')$ is a homomorphism. The induced action map $N\times M'\to M'$, $\bigl(h,\pi(x)\bigr)\mapsto\pi(hx)$, is continuous, because $\mathrm{id}\times\pi$ is an open surjection and $(h,x)\mapsto\pi(hx)$ is continuous; hence $\nu$ is continuous for the compact-open topology on $I(M')$, which by Standard Fact~\ref{std:MS} is its Lie group topology. Put $\widetilde G=\nu^{-1}(G')$, a closed, hence Lie, subgroup of $I$ containing $\Gamma$ (as $\nu(\Gamma)=\{\mathrm{id}\}$). By (b), $\nu(\widetilde G)=G'$. Then $\widetilde G$ is transitive on $M$: given $p,q\in M$ choose $g'\in G'$ with $g'\pi(p)=\pi(q)$ and $g\in\widetilde G$ with $\nu(g)=g'$; then $\pi(gp)=\pi(q)$, so $\gamma gp=q$ for some $\gamma\in\Gamma\subseteq\widetilde G$.

\emph{(d) Passing to the identity component.} By Lemma~\ref{lem:identitycomponent}, $\widetilde G^{\,0}$ is transitive on $M$. Conjugation defines a homomorphism $\widetilde G^{\,0}\to\Aut(\Gamma)$, continuous into a finite group, hence trivial by connectedness; thus $\widetilde G^{\,0}$ centralizes $\Gamma$. Since $\widetilde G^{\,0}$ is connected and contains $e$, it lies in $I_0$. Hence $\widetilde G^{\,0}\subseteq Z_{I_0}(\Gamma)$, and $Z_{I_0}(\Gamma)$ is transitive.
\end{proof}

\begin{proposition}\label{prop:criterion}
Let $G$ be a compact, connected, simply connected Lie group with simple Lie algebra,
equipped with a left-invariant metric $ds^2$; let $K$ be as in
Corollary~\ref{cor:I0}, and let $\Gamma\subset G$ be a finite subgroup acting on $G$ by
left translations. Put $C=Z_G(\Gamma)$. If
\[
\dim C+\dim K-\dim(C\cap K)<\dim G,
\]
then $\Gamma\backslash(G,ds^2)$ is not homogeneous.
\end{proposition}

\begin{proof}
The group $\ell(\Gamma)$ is a finite group of isometries acting freely (a left translation by $\gamma\neq e$ has no fixed point). Suppose the quotient were homogeneous. By Proposition~\ref{prop:lifting}, $Z_{I_0}(\ell(\Gamma))$ acts transitively on $G$.

By Corollary~\ref{cor:I0} every $\phi\in I_0$ is of the form $\ell(g_1)r(g_2)$ with $g_2\in K^0$. For $\gamma\in\Gamma$ and $x\in G$,
\[
\phi\bigl(\ell(\gamma)x\bigr)=g_1\gamma xg_2^{-1},\qquad
\ell(\gamma)\bigl(\phi(x)\bigr)=\gamma g_1xg_2^{-1},
\]
so $\phi$ commutes with $\ell(\gamma)$ if and only if $g_1\gamma=\gamma g_1$; this condition is unchanged if $(g_1,g_2)$ is replaced by $(g_1z,g_2z)$ with $z$ central. Hence
\[
Z_{I_0}\bigl(\ell(\Gamma)\bigr)=\ell(C)\,r(K^0),
\]
the image of $C\times K^0$ acting on $G$ by $(c,a)\cdot x=cxa^{-1}$. The stabilizer of $e$ for this action is $\{(z,z):z\in C\cap K^0\}$, so by Standard Fact~\ref{std:transitive} the orbit of $e$ is the compact embedded submanifold $CK^0$ with
\[
\dim(CK^0)=\dim C+\dim K^0-\dim(C\cap K^0)=\dim C+\dim K-\dim(C\cap K)<\dim G .
\]
Here $\dim K^0=\dim K$, and $\dim(C\cap K^0)=\dim(C\cap K)$ because the connected group $(C\cap K)^0$ is contained in $C\cap K^0\subseteq C\cap K$. Thus the orbit of $e$ is a proper subset of $G$ and $Z_{I_0}(\ell(\Gamma))$ is not transitive -- a contradiction.
\end{proof}

\begin{remark}\label{rem:excludesall}
The hypothesis of Proposition~\ref{prop:lifting} is homogeneity of the quotient, i.e.\ transitivity of the \emph{full} isometry group $I(M')$; the proof manufactures from it a connected transitive group of isometries of $M$ centralizing $\Gamma$. Consequently Proposition~\ref{prop:criterion} rules out every transitive group of isometries of the quotient, not only those visibly induced by translations.
\end{remark}

\section{Persistence of globally minimizing geodesics}\label{sec:persistence}

Throughout this section $G\subseteq\U(m)$ is a compact connected Lie group with Lie algebra $\g\subseteq\uu(m)$, and
\[
\beta(u,w)=\tfrac1m\,\re\tr(\bar u^{\,t}w)
\]
is the normalized bi-invariant inner product on $\g$. We write $\exp$ for the Lie-group exponential (the matrix exponential) and, for a left-invariant metric $g$, $\Exp_g$ for its Riemannian exponential at $e$, viewed as a map $\g\to G$ via the left trivialization.

\begin{lemma}\label{lem:biinvexp}
For the bi-invariant metric $\beta$ one has $\nabla_XY=\tfrac12[X,Y]$ on left-invariant fields, and $\Exp_\beta=\exp$. In particular every $\beta$-geodesic through $e$ is a one-parameter subgroup $t\mapsto\exp(t\xi)$, of speed $\beta(\xi,\xi)^{1/2}$.
\end{lemma}

\begin{proof}
For left-invariant $X,Y,Z$ the Koszul formula reduces to
\[
2\beta(\nabla_XY,Z)=\beta([X,Y],Z)-\beta([Y,Z],X)+\beta([Z,X],Y),
\]
and $\Ad$-invariance of $\beta$ gives $\beta([Y,Z],X)=-\beta(Z,[Y,X])=\beta([X,Y],Z)$ and likewise $\beta([Z,X],Y)=\beta([X,Y],Z)$; hence $2\beta(\nabla_XY,Z)=\beta([X,Y],Z)$ for all $Z$. Taking $X=Y=\xi$ gives $\nabla_\xi\xi=0$, so one-parameter subgroups are geodesics; by uniqueness of geodesics with given initial velocity, $\Exp_\beta=\exp$ and all geodesics through $e$ are of this form.
\end{proof}

For $0<r<\pi$ set
\[
D_r=\{u\in\g:\ \opnorm{u}<r\},
\]
an open, bounded, convex neighbourhood of $0$ with compact closure $\overline{D_r}=\{\opnorm{u}\leq r\}$.

\begin{lemma}\label{lem:Dr}
Let $0<r<\pi$. Then $\exp$ is injective on $\overline{D_r}$, and its differential is nonsingular at every point of $\overline{D_r}$.
\end{lemma}

\begin{proof}
Let $u\in\overline{D_r}\subseteq\uu(m)$. Then $u$ is skew-Hermitian, so it is unitarily diagonalizable with eigenvalues $i\theta_1,\dots,i\theta_m$, $\theta_a\in\RR$, and $\opnorm u=\max_a|\theta_a|\leq r<\pi$.

\emph{Injectivity.} Let $\mathrm{Log}$ denote the principal matrix logarithm, defined on the set of unitary matrices having no eigenvalue $-1$: in a unitary basis diagonalizing such a matrix with eigenvalues $e^{i\vartheta_a}$, $\vartheta_a\in(-\pi,\pi)$, it returns the skew-Hermitian matrix with eigenvalues $i\vartheta_a$ and the same eigenspaces. For $u\in\overline{D_r}$, diagonalize $u$ unitarily with eigenvalues $i\theta_a$, $\theta_a\in[-r,r]\subset(-\pi,\pi)$; then $\exp(u)$ is diagonal in the same basis with entries $e^{i\theta_a}\neq-1$, and $\mathrm{Log}(\exp u)=u$. Hence $\exp(u)=\exp(u')$ with $u,u'\in\overline{D_r}$ forces $u=\mathrm{Log}(\exp u)=\mathrm{Log}(\exp u')=u'$.

\emph{Nonsingularity.} One has $(d\exp)_u=d\ell(\exp u)\circ\psi(\ad u)$ with $\psi(z)=(1-e^{-z})/z$ (interpreted as $1$ at $z=0$). The function $\psi$ vanishes exactly on $2\pi i\ZZ\smallsetminus\{0\}$. The eigenvalues of $\ad u$ on $\mathfrak{gl}(m,\CC)$, hence on the complexification of $\g$, are the numbers $i(\theta_a-\theta_b)$, and
\[
|\theta_a-\theta_b|\leq 2\opnorm u\leq 2r<2\pi .
\]
Therefore no eigenvalue of $\ad u$ lies in $2\pi i\ZZ\smallsetminus\{0\}$, so $\psi(\ad u)$ is invertible and $(d\exp)_u$ is nonsingular.
\end{proof}

\begin{lemma}\label{lem:persistinj}
Let $P$ and $\mathcal N$ be smooth manifolds, $\mathcal M$ a smooth manifold, $F\colon P\times\mathcal N\to\mathcal M$ smooth, and $L\subset\mathcal N$ compact. Suppose that for some $p_0\in P$ the map $F_{p_0}:=F(p_0,\cdot)$ is injective on $L$ and that $(dF_{p_0})_\zeta$ is injective for every $\zeta\in L$. Then there is a neighbourhood $U$ of $p_0$ in $P$ such that $F_p$ is injective on $L$ for every $p\in U$.
\end{lemma}

\begin{proof}
Suppose not. Then there are $p_q\to p_0$ and points $\xi_q\neq\eta_q$ in $L$ with $F_{p_q}(\xi_q)=F_{p_q}(\eta_q)$. By compactness of $L$ we may pass to subsequences with $\xi_q\to\xi_*$ and $\eta_q\to\eta_*$ in $L$. By joint continuity, $F_{p_0}(\xi_*)=F_{p_0}(\eta_*)$, and injectivity of $F_{p_0}$ on $L$ gives $\xi_*=\eta_*=:\xi$.

Choose a chart $\varphi\colon W\to\RR^d$ of $\mathcal M$ around $F_{p_0}(\xi)$ and a chart of $\mathcal N$ around $\xi$, in which we regard a closed ball $\overline B_\rho(\xi)$. Since $F$ is continuous and $\{p_0\}\times\overline B_\rho(\xi)$ is compact, after shrinking $\rho>0$ and choosing a small enough neighbourhood $U_0$ of $p_0$ we have
\[
F_p\bigl(\overline B_\rho(\xi)\bigr)\subset W\qquad(p\in U_0).
\]
Set $h_p=\varphi\circ F_p$ on $\overline B_\rho(\xi)$. The linear map $A=(dh_{p_0})_\xi$
is injective, so $|A\zeta|\geq c|\zeta|$ for some $c>0$. Choose a neighbourhood
$U_1$ of $p_0$ with $\overline{U_1}$ compact and $\overline{U_1}\subset U_0$. The map
$(p,\zeta)\mapsto(dh_p)_\zeta$ is continuous on the compact set
$\overline{U_1}\times\overline B_\rho(\xi)$; hence, after shrinking $\rho$ and $U_1$
if necessary,
\[
\bigl\lVert (dh_p)_\zeta-A\bigr\rVert\leq \tfrac c2
\qquad\bigl(\zeta\in\overline B_\rho(\xi),\ p\in U_1\bigr).
\]
For $\zeta_1,\zeta_2\in\overline B_\rho(\xi)$ the segment joining them lies in the ball, and
\[
h_p(\zeta_1)-h_p(\zeta_2)=A(\zeta_1-\zeta_2)+\int_0^1\Bigl[(dh_p)_{\zeta_2+\tau(\zeta_1-\zeta_2)}-A\Bigr](\zeta_1-\zeta_2)\,d\tau,
\]
whence $|h_p(\zeta_1)-h_p(\zeta_2)|\geq \tfrac c2|\zeta_1-\zeta_2|$. Thus $F_p$ is injective on $\overline B_\rho(\xi)$ for every $p\in U_1$. But for large $q$ we have $p_q\in U_1$ and $\xi_q,\eta_q\in\overline B_\rho(\xi)$ with $\xi_q\neq\eta_q$ and equal images -- a contradiction.
\end{proof}

\begin{theorem}\label{thm:persistence}
Let $G\subseteq\U(m)$ be a compact connected Lie group with normalized bi-invariant form $\beta$, and let $S$ be a compact smooth manifold. Suppose given symmetric bilinear forms $b_\sigma$ on $\g$ depending smoothly on $\sigma\in S$, such that
\[
\ip{u}{w}_{s,\sigma}=\beta(u,w)+(s-1)\,b_\sigma(u,w)
\]
is positive definite for every $s>0$ and every $\sigma\in S$; write $g_{s,\sigma}$ for the associated left-invariant metric and $d_{s,\sigma}$ for its distance. Suppose $v\in\g$ satisfies:
\begin{itemize}
\item[(P1)] $\ip{\Ad(g)v}{\Ad(g)v}_{s,\sigma}=\ip{v}{v}_{s,\sigma}=:\lambda_{s,\sigma}^2$ for all $g\in G$, $s>0$, $\sigma\in S$; moreover $\beta(v,v)=1$ and $\opnorm{v}=1$;
\item[(P2)] for every $t_0\in(0,\pi)$ the curve $t\mapsto\exp(tv)$, $t\in[0,t_0]$, is the unique minimizing unit-speed $\beta$-geodesic from $e$ to $\exp(t_0v)$, and $d_\beta\bigl(e,\exp(t_0v)\bigr)=t_0$;
\item[(P3)] $-v\in\Ad(G)v$.
\end{itemize}
Then for every $t_0$ with $0<|t_0|<\pi$ there exists $\varepsilon(t_0)>0$, independent of $\sigma$, such that for all $s$ with $|s-1|<\varepsilon(t_0)$ and all $\sigma\in S$:
\begin{enumerate}
\item for every $u\in\mathcal O:=\Ad(G)v$ the curve $t\mapsto\exp(tu)$, $t\in[0,|t_0|]$, is a globally minimizing $g_{s,\sigma}$-geodesic, and $d_{s,\sigma}\bigl(e,\exp(|t_0|u)\bigr)=|t_0|\lambda_{s,\sigma}$;
\item the left translation $\ell\bigl(\exp(t_0v)\bigr)$ is a CW-translation of $(G,g_{s,\sigma})$, of displacement $|t_0|\lambda_{s,\sigma}$.
\end{enumerate}
\end{theorem}

\begin{proof}
Assume first $t_0\in(0,\pi)$, and set $r=\tfrac{t_0+\pi}{2}\in(t_0,\pi)$ and $D=D_r$. Note that $\mathcal O=\Ad(G)v$ is compact (a continuous image of $G$) and, since $\Ad(g)$ acts by conjugation by a unitary matrix, $\opnorm{u}=1$ and $\beta(u,u)=1$ for every $u\in\mathcal O$.

\emph{Step 0: (P2) along the orbit.} Let $u=\Ad(h)v$. The map $c_h$ is an isometry of $\beta$ fixing $e$ and satisfies $c_h(\exp(tv))=\exp(tu)$. Transporting (P2) by $c_h$: for every $t_0\in(0,\pi)$ the curve $t\mapsto\exp(tu)$, $t\in[0,t_0]$, is the unique minimizing unit-speed $\beta$-geodesic from $e$ to $\exp(t_0u)$, and $d_\beta(e,\exp(t_0u))=t_0$.

\emph{Step 1: joint smoothness of the Riemannian exponential.} Let $g(t)$ be a curve in $G$ and $\xi(t)=d\ell\bigl(g(t)^{-1}\bigr)\dot g(t)$ its left logarithmic derivative. For a left-invariant metric with inner product $\ip{\cdot}{\cdot}_{s,\sigma}$ the geodesic equation is the Euler-Arnold system
\begin{equation}\label{eq:EulerArnold}
\dot g=d\ell(g)\xi,\qquad
\ip{\dot\xi}{\eta}_{s,\sigma}=\ip{\xi}{[\xi,\eta]}_{s,\sigma}\quad\text{for all }\eta\in\g .
\end{equation}
Indeed, the Koszul formula with $X=Y=\xi$ gives $\ip{\nabla_\xi\xi}{\eta}_{s,\sigma}=-\ip{[\xi,\eta]}{\xi}_{s,\sigma}$, while the left trivialization of $\nabla_{\dot g}\dot g$ is $\dot\xi+\nabla_\xi\xi$; setting this to zero yields \eqref{eq:EulerArnold}.

Fix a basis of $\g$. The second equation of \eqref{eq:EulerArnold} determines $\dot\xi$ by multiplying a quadratic expression in $\xi$ by the inverse of the Gram matrix of $\ip{\cdot}{\cdot}_{s,\sigma}$. That matrix is affine in $s$, smooth in $\sigma$, and invertible for all $s>0$ and $\sigma\in S$; hence \eqref{eq:EulerArnold} is a first-order ODE on $G\times\g$ whose vector field is smooth jointly in the phase variables and in the parameter $(s,\sigma)\in(0,\infty)\times S$. Taking $\eta=\xi$ in \eqref{eq:EulerArnold} gives
\[
\tfrac{d}{dt}\ip{\xi}{\xi}_{s,\sigma}=2\ip{\xi}{[\xi,\xi]}_{s,\sigma}=0,
\]
so $\xi$ is bounded along solutions; with $G$ compact, all solutions are complete. By Standard Fact~\ref{std:ODE}, applied with parameter manifold $(0,\infty)\times S$, the time-one map $\Exp_{s,\sigma}\colon\g\to G$ and its differential in the $\g$-variable are smooth jointly in $\bigl((s,\sigma),\xi\bigr)$. By Lemma~\ref{lem:biinvexp}, $\Exp_{1,\sigma}=\exp$ for every $\sigma$.

\emph{Step 2: uniform injectivity on $\overline D$.} Apply Lemma~\ref{lem:persistinj} with $P=(0,\infty)\times S$, $\mathcal N=\g$, $L=\overline D$, $F\bigl((s,\sigma),\xi\bigr)=\Exp_{s,\sigma}(\xi)$, and base points $p_0=(1,\sigma)$. By Lemma~\ref{lem:Dr}, $F_{(1,\sigma)}=\exp$ is injective on $\overline D$ with nonsingular differential at every point of $\overline D$ (here $r<\pi$). Lemma~\ref{lem:persistinj} yields, for each $\sigma\in S$, a neighbourhood $U_\sigma\subset(0,\infty)\times S$ of $(1,\sigma)$ on which $F_p|_{\overline D}$ is injective. The union $\bigcup_\sigma U_\sigma$ is an open neighbourhood of the compact set $\{1\}\times S$, so by the tube lemma it contains a slab $(1-\varepsilon_1,1+\varepsilon_1)\times S$ for some $\varepsilon_1\in(0,\tfrac12)$. Thus
\begin{equation}\label{eq:uniforminj}
\Exp_{s,\sigma}\big|_{\overline D}\ \text{is injective for all }|s-1|<\varepsilon_1,\ \sigma\in S .
\end{equation}

\emph{Step 3: the candidate curves are geodesics.} Let $u\in\mathcal O$. By (P1) and Lemma~\ref{lem:CKgeodesic}, $t\mapsto\exp(tu)$ is a $g_{s,\sigma}$-geodesic of speed $\lambda_{s,\sigma}$; hence $\Exp_{s,\sigma}(tu)=\exp(tu)$ for all $t$, and the curve on $[0,t_0]$ has $g_{s,\sigma}$-length $t_0\lambda_{s,\sigma}$.

\emph{Step 4: global minimality for $s$ near $1$.} We claim there is $\varepsilon_0\in(0,\varepsilon_1]$ such that for $|s-1|<\varepsilon_0$, all $\sigma\in S$ and all $u\in\mathcal O$,
\[
d_{s,\sigma}\bigl(e,\exp(t_0u)\bigr)=t_0\lambda_{s,\sigma},
\]
i.e.\ the curves of Step 3 are globally minimizing. Suppose not. Then for every positive integer $q$ there are $s_q,\sigma_q,u_q$ with
\[
|s_q-1|<\min\{\varepsilon_1,1/q\},\qquad \sigma_q\in S,\qquad u_q\in\mathcal O,
\]
\[
d_{s_q,\sigma_q}\bigl(e,\exp(t_0u_q)\bigr)<t_0\lambda_{s_q,\sigma_q}.
\]
By Standard Fact~\ref{std:HR} choose a minimizing $g_{s_q,\sigma_q}$-geodesic from $e$ to $\exp(t_0u_q)$ and write it as $t\mapsto\Exp_{s_q,\sigma_q}(tw_q)$, $t\in[0,1]$, for some $w_q\in\g$. Then
\begin{equation}\label{eq:competitor}
\Exp_{s_q,\sigma_q}(w_q)=\exp(t_0u_q),\qquad
\ip{w_q}{w_q}_{s_q,\sigma_q}^{1/2}<t_0\lambda_{s_q,\sigma_q},
\end{equation}
and in particular $w_q\neq t_0u_q$ by Step 3. No membership of $w_q$ in $D$ is assumed.

The set $[\tfrac12,\tfrac32]\times S$ is compact and each $\ip{\cdot}{\cdot}_{s,\sigma}$ is positive definite, so by continuity there is $c>0$ with $\ip{\zeta}{\zeta}_{s,\sigma}\geq c\,\beta(\zeta,\zeta)$ for all $\zeta\in\g$, $(s,\sigma)\in[\tfrac12,\tfrac32]\times S$; likewise $\lambda_{s,\sigma}$ is bounded on that set. By \eqref{eq:competitor}, $(w_q)$ is $\beta$-bounded. Passing to subsequences we may assume
\[
\sigma_q\to\sigma_0\in S,\qquad u_q\to u_0\in\mathcal O,\qquad w_q\to w_0\in\g .
\]
Since $b_\sigma$ is bounded on the compact $S$ and $s_q\to1$, the forms $\ip{\cdot}{\cdot}_{s_q,\sigma_q}$ converge to $\beta$ uniformly on $\beta$-bounded subsets of $\g$, and $\lambda_{s_q,\sigma_q}\to\beta(v,v)^{1/2}=1$. Passing to the limit in the second part of \eqref{eq:competitor} gives
\begin{equation}\label{eq:limitlength}
\beta(w_0,w_0)^{1/2}\leq t_0 .
\end{equation}
By the joint continuity of Step 1 and $\Exp_{1,\sigma}=\exp$, the first part of \eqref{eq:competitor} gives
\[
\exp(w_0)=\lim_q\Exp_{s_q,\sigma_q}(w_q)=\lim_q\exp(t_0u_q)=\exp(t_0u_0).
\]
By Lemma~\ref{lem:biinvexp} the curve $t\mapsto\exp(tw_0)$, $t\in[0,1]$, is a $\beta$-geodesic from $e$ to $\exp(t_0u_0)$ of $\beta$-length $\beta(w_0,w_0)^{1/2}$, which by \eqref{eq:limitlength} is at most $t_0=d_\beta(e,\exp(t_0u_0))$ (Step 0). Hence its length is exactly $t_0$ and it is minimizing. Reparametrizing it by arclength on $[0,t_0]$ and invoking the uniqueness in Step 0, its initial unit vector must be $u_0$; therefore $w_0=t_0u_0$.

Since $\opnorm{t_0u_0}=t_0<r$, the vector $t_0u_0$ lies in the open set $D$. As $w_q\to w_0=t_0u_0$, we have $w_q\in D$ for all large $q$; and $\opnorm{t_0u_q}=t_0<r$ gives $t_0u_q\in D$ for all $q$. For large $q$, then, $w_q$ and $t_0u_q$ are two \emph{distinct} points of $\overline D$ with
\[
\Exp_{s_q,\sigma_q}(w_q)=\exp(t_0u_q)=\Exp_{s_q,\sigma_q}(t_0u_q)
\]
and $|s_q-1|<\varepsilon_1$, contradicting \eqref{eq:uniforminj}. This proves the claim; set $\varepsilon(t_0)=\varepsilon_0$.

\emph{Step 5: displacement.} Let $|s-1|<\varepsilon(t_0)$, $\sigma\in S$, $g\in G$. Left invariance of $g_{s,\sigma}$ and $\Ad(g^{-1})v\in\mathcal O$ give
\[
d_{s,\sigma}\bigl(g,\exp(t_0v)g\bigr)=d_{s,\sigma}\bigl(e,g^{-1}\exp(t_0v)g\bigr)
=d_{s,\sigma}\bigl(e,\exp\bigl(t_0\Ad(g^{-1})v\bigr)\bigr)=t_0\lambda_{s,\sigma}
\]
by Step 4. So $\ell(\exp(t_0v))$ is a CW-translation of displacement $t_0\lambda_{s,\sigma}$, and (1), (2) hold for $t_0\in(0,\pi)$.

Finally let $t_0\in(-\pi,0)$ and put $v'=-v$. By (P3) we have $v'\in\mathcal O$, hence $\Ad(G)v'=\mathcal O$; consequently $v'$ satisfies (P1) with the same $\lambda_{s,\sigma}$, it satisfies (P2) by Step 0 (applied to $v'\in\mathcal O$), it satisfies $\beta(v',v')=1$ and $\opnorm{v'}=1$, and it satisfies (P3) because $-v'=v\in\mathcal O=\Ad(G)v'$. Since $\exp(t_0v)=\exp\bigl(|t_0|v'\bigr)$ with $|t_0|\in(0,\pi)$, the case already proved, applied to $v'$, yields a threshold, which we call $\varepsilon(t_0)$, and conclusions (1) and (2) with displacement $|t_0|\lambda_{s,\sigma}$.
\end{proof}

\begin{remark}
Only $|t_0|<\pi$ is used, and this is sharp for the argument: at $t_0=\pi$ the uniqueness in (P2) fails in the applications below, because $\exp(\pi\Ad(g)v)=-I$ for every $g$. The elements with $t_0=\pi$ are handled separately, and trivially, by Lemma~\ref{lem:centralizercriterion}.
\end{remark}

\section{The construction on \texorpdfstring{$\Sp(n)$}{Sp(n)}}\label{sec:spn}

Fix $n\geq2$. We use the embedding $\iota\colon\Sp(n)\hookrightarrow\U(2n)$ of Section~\ref{sec:notation}; with $m=2n$ the normalized form of Section~\ref{sec:persistence} is, by \eqref{eq:iotatrace},
\[
\beta=\tfrac1n\ipbi{\cdot}{\cdot}\quad\text{on }\spn(n).
\]
Put $v=iI_n\in\spn(n)$. Then $\ipbi{v}{v}=n$, so $\beta(v,v)=1$, and $\iota(v)$ has eigenvalues $\pm\sqrt{-1}$, each of multiplicity $n$, so $\opnorm{v}=1$. For a unit $x_0\in\HH^n$ recall
\[
Q_{x_0}(u)=|ux_0|^2,\qquad
B_{x_0}(u,w)=\re\bigl(\overline{(ux_0)}^{\,t}(wx_0)\bigr),
\]
\[
\ip{u}{w}_s=\ipbi{u}{w}+(s-1)B_{x_0}(u,w).
\]
All assertions of Theorem~\ref{thm:main} are invariant under a global rescaling of the metric, so we may and do apply Section~\ref{sec:persistence} to $\tfrac1n\ip{\cdot}{\cdot}_s=\beta+(s-1)\,b_{x_0}$ with $b_{x_0}=\tfrac1nB_{x_0}$, which depends polynomially, hence smoothly, on $x_0\in S=S^{4n-1}$.

We write $\mathcal N(x)=\{u\in\spn(n):ux=0\}$.

\begin{lemma}\label{lem:qspectral}
Every $u\in\spn(n)$ can be written $u=g\,\diag(a_1i,\dots,a_ni)\,g^{-1}$ with $g\in\Sp(n)$ and $a_1\geq\cdots\geq a_n\geq0$.
\end{lemma}

\begin{proof}
This is the spectral theorem for quaternionic skew-Hermitian matrices: $u$ is diagonalizable by an element of $\Sp(n)$ with purely imaginary quaternionic diagonal entries, and each diagonal entry $q$ with $\bar q=-q$ is $\Sp(1)$-conjugate to $|q|\,i$. The signs may be normalized: conjugation of the $p$-th entry by $j$ replaces $a_pi$ by $j(a_pi)j^{-1}=-a_pi$, since $jij^{-1}=-i$; and $\diag(1,\dots,j,\dots,1)\in\Sp(n)$. Reordering by a permutation matrix, which lies in $\Sp(n)$, arranges $a_1\geq\cdots\geq a_n\geq0$.
\end{proof}

\begin{lemma}\label{lem:posdef}
For every unit $x_0\in\HH^n$ and every $s>0$ the form $\ip{\cdot}{\cdot}_s$ is a positive-definite inner product on $\spn(n)$, and it is $\Ad(\Sp(n))$-invariant if and only if $s=1$.
\end{lemma}

\begin{proof}
Extend $x_0$ to an $\HH$-orthonormal basis of $\HH^n$, so that $x_0=e_1$ in the new coordinates. Then $Q_{x_0}(u)=\sum_{p=1}^n|u_{p1}|^2\leq\sum_{p,q}|u_{pq}|^2=\ipbi{u}{u}$. Hence
\[
\ip{u}{u}_s=\ipbi{u}{u}+(s-1)Q_{x_0}(u)\geq\min(1,s)\,\ipbi{u}{u}>0\qquad(u\neq0),
\]
which proves positive definiteness for all $s>0$.

For $s=1$ we have $\ip{\cdot}{\cdot}_1=\ipbi{\cdot}{\cdot}$, which is $\Ad$-invariant. Conversely, suppose $\ip{\cdot}{\cdot}_s$ is $\Ad$-invariant for some $s\neq1$. Then $(s-1)B_{x_0}=\ip{\cdot}{\cdot}_s-\ipbi{\cdot}{\cdot}$ is an $\Ad$-invariant symmetric bilinear form on the simple algebra $\spn(n)$, so $B_{x_0}$ is $\Ad$-invariant, and by Lemma~\ref{lem:invform} $B_{x_0}=\lambda\ipbi{\cdot}{\cdot}$ for some $\lambda\in\RR$. Now $B_{x_0}(v,v)=Q_{x_0}(v)=|ix_0|^2=1\neq0$, so $\lambda\neq0$ and $B_{x_0}$ is nondegenerate. But $B_{x_0}$ vanishes identically on $\mathcal N(x_0)$, which in the adapted basis is $\{\diag(0,u'):u'\in\spn(n-1)\}\cong\spn(n-1)\neq0$ because $n\geq2$. This is a contradiction.
\end{proof}

\begin{proposition}\label{prop:CK}
For every $g\in\Sp(n)$, every unit $x_0\in\HH^n$ and every $s>0$, the element $w=\Ad(g)v$ satisfies
\[
w^2=-I_n,\qquad Q_{x_0}(w)=1,\qquad \ipbi{w}{w}=n,\qquad \ip{w}{w}_s=n+(s-1).
\]
Consequently, with $\beta=\tfrac1n\ipbi{\cdot}{\cdot}$ and $b_{x_0}=\tfrac1nB_{x_0}$, hypothesis (P1) of Theorem~\ref{thm:persistence} holds with
\[
\lambda_{s,x_0}^2=1+\tfrac{s-1}{n}>0 .
\]
\end{proposition}

\begin{proof}
Since $v^2=(iI_n)^2=-I_n$, we get $w^2=gv^2g^{-1}=-I_n$. As $w\in\spn(n)$ we have $\bar w^{\,t}=-w$, so
\[
Q_{x_0}(w)=\overline{(wx_0)}^{\,t}(wx_0)=\bar x_0^{\,t}\bar w^{\,t}wx_0=-\bar x_0^{\,t}w^2x_0=\bar x_0^{\,t}x_0=1 .
\]
Also $\ipbi{w}{w}=\ipbi{v}{v}=n$ by $\Ad$-invariance. Hence $\ip{w}{w}_s=n+(s-1)$, independently of $g$ and of $x_0$. Dividing by $n$ gives $\lambda_{s,x_0}^2=1+(s-1)/n$, which is positive for $s>0$ since $n\geq2$. Finally $\beta(v,v)=1$ and $\opnorm v=1$ were noted above.
\end{proof}

\begin{lemma}\label{lem:P3}
$\Ad(jI_n)v=-v$; in particular (P3) holds.
\end{lemma}

\begin{proof}
We have $jI_n\in\Sp(n)$, since $\overline{(jI_n)}^{\,t}(jI_n)=(-jI_n)(jI_n)=-j^2I_n=I_n$, and $(jI_n)^{-1}=-jI_n$. Moreover $ji=-ij$ gives $jij=-ij^2=i$, hence
\[
j\,i\,j^{-1}=j\,i\,(-j)=-(jij)=-i .
\]
Applying this entrywise, $\Ad(jI_n)(iI_n)=-iI_n=-v$.
\end{proof}

\begin{lemma}\label{lem:geodesic}
Equip $\Sp(n)$ with $\beta=\tfrac1n\ipbi{\cdot}{\cdot}$ and let $t_0\in(0,\pi)$. Then $c(t)=\exp(tv)=e^{it}I_n$, $t\in[0,t_0]$, is the unique minimizing unit-speed $\beta$-geodesic from $e$ to $e^{it_0}I_n$, and $d_\beta(e,e^{it_0}I_n)=t_0$. Thus (P2) holds.
\end{lemma}

\begin{proof}
The curve $c$ is a $\beta$-geodesic of speed $\beta(v,v)^{1/2}=1$ by Lemma~\ref{lem:biinvexp}. By that same lemma, every unit-speed $\beta$-geodesic from $e$ is of the form $c_1(t)=\exp(t\xi)$ with $\beta(\xi,\xi)=1$. Suppose $c_1$ reaches $e^{it_0}I_n$ at some time $t_1>0$.

By Lemma~\ref{lem:qspectral}, $\xi=g_1\diag(a_1i,\dots,a_ni)g_1^{-1}$ with $g_1\in\Sp(n)$, $a_p\geq0$ and $\tfrac1n\sum_pa_p^2=1$. Then
\[
e^{it_0}I_n=\exp(t_1\xi)=g_1\diag\bigl(e^{ia_1t_1},\dots,e^{ia_nt_1}\bigr)g_1^{-1}.
\]
Applying $\iota$ and comparing spectra in $\U(2n)$: the left-hand side has eigenvalues $e^{\pm\sqrt{-1}t_0}$, each with multiplicity $n$, and the right-hand side has eigenvalues $e^{\pm\sqrt{-1}a_pt_1}$, $p=1,\dots,n$. Hence for each $p$,
\[
a_pt_1\in\{\,\pm t_0+2\pi\ZZ\,\}.
\]
Since $a_pt_1\geq0$ and $0<t_0<\pi$, the smallest non-negative element of $\pm t_0+2\pi\ZZ$ is $t_0$; therefore $a_pt_1\geq t_0>0$ for every $p$. Consequently
\[
t_1^2=\tfrac1n\sum_p a_p^2t_1^2\geq\tfrac1n\cdot n\cdot t_0^2=t_0^2,
\]
so $t_1\geq t_0$; thus $d_\beta(e,e^{it_0}I_n)=t_0$, attained by $c$.

Suppose $t_1=t_0$. Then $a_pt_0\geq t_0$ gives $a_p\geq1$ for all $p$, and $\tfrac1n\sum a_p^2=1$ forces $a_p=1$ for all $p$. Hence $\xi=g_1(iI_n)g_1^{-1}=\Ad(g_1)v$. The endpoint condition now reads
\[
e^{it_0}I_n=\exp(t_0\Ad(g_1)v)=g_1\bigl(e^{it_0}I_n\bigr)g_1^{-1},
\]
so $g_1$ commutes with $e^{it_0}I_n=\cos t_0\,I_n+\sin t_0\,v$. As $\sin t_0\neq0$, $g_1$ commutes with $v$, whence $\xi=v$ and $c_1=c$. This is the asserted uniqueness.
\end{proof}

\begin{lemma}\label{lem:centralizer}
$Z(\Sp(n))=\{\pm I_n\}$ and $Z_{\Sp(n)}(v)=\U(n)$, of dimension $n^2$, where $\U(n)$ is the subgroup of matrices with entries in $\CC$. Moreover, for $t_0$ with $\sin t_0\neq0$ and $\gamma=\exp(t_0v)=e^{it_0}I_n$ one has $Z_{\Sp(n)}(\gamma)=Z_{\Sp(n)}(v)=\U(n)$. In particular, for $N\geq3$,
\[
Z_{\Sp(n)}(\Gamma_{n,N})=\U(n),
\]
and the generator $e^{2\pi i/N}I_n$ is not central.
\end{lemma}

\begin{proof}
Write $g=A+Bj$ with $A,B\in\CC^{n\times n}$. Using $ji=-ij$ we get
\[
g\,(iI_n)=iA-iBj,\qquad (iI_n)\,g=iA+iBj,
\]
so $g$ commutes with $v=iI_n$ if and only if $B=0$, i.e.\ $g\in\U(n)$; and $\dim\U(n)=n^2$.

Next, $\gamma=e^{it_0}I_n=\cos t_0\,I_n+\sin t_0\,v$. If $\sin t_0\neq0$, then $g$ commutes with $\gamma$ if and only if it commutes with $v$. For $N\geq3$ we have $t_0=2\pi/N\in(0,\pi)$ with $\sin t_0\neq0$, so $Z_{\Sp(n)}(\Gamma_{n,N})=Z_{\Sp(n)}\bigl(e^{2\pi i/N}I_n\bigr)=\U(n)$, and this generator is not central because $\U(n)\neq\Sp(n)$ for $n\geq1$.

Finally, let $z\in Z(\Sp(n))$. Then $z$ commutes with $v$, so $z=A\in\U(n)$ by the first paragraph. As $z$ commutes with every element of $\U(n)\subset\Sp(n)$, we get $A\in Z(\U(n))=\{\lambda I_n:\lambda\in\CC,\ |\lambda|=1\}$. As $z$ commutes with $jI_n$, and $(jI_n)(\lambda I_n)=(\bar\lambda j)I_n=(\lambda I_n)(jI_n)$ forces $\lambda=\bar\lambda$, the scalar $\lambda$ is real, hence $\lambda=\pm1$. Conversely $\pm I_n$ are central.
\end{proof}

\begin{proposition}\label{prop:Ks}
Let $x_0\in\HH^n$ be a unit vector and $s\neq1$. Then
\[
K_s:=\{a\in\Sp(n):\ \Ad(a)\ \text{preserves}\ \ip{\cdot}{\cdot}_s\}
\]
is independent of $s\neq1$ and equals $\Stab_{\Sp(n)}(x_0\HH)$. It is isomorphic to $\Sp(1)\times\Sp(n-1)$, is connected, and
\[
\dim K_s=3+(n-1)(2n-1)=2n^2-3n+4 .
\]
\end{proposition}

\begin{proof}
Since $\Ad(a)$ preserves $\ipbi{\cdot}{\cdot}$ for every $a$, and $s\neq1$, membership in $K_s$ is equivalent to preservation of $Q_{x_0}$. Thus $K_s=K_Q:=\{a:Q_{x_0}\circ\Ad(a)=Q_{x_0}\}$, independent of $s\neq1$.

For $a\in\Sp(n)$ and $u\in\spn(n)$,
\[
Q_{x_0}\bigl(\Ad(a)u\bigr)=|a\,u\,a^{-1}x_0|^2=|u\,a^{-1}x_0|^2=Q_{y}(u),\qquad y:=a^{-1}x_0,
\]
using that $a$ is an isometry of $\HH^n$. So $a\in K_Q$ if and only if $Q_y=Q_{x_0}$ as functions on $\spn(n)$.

If $ax_0=x_0q$ with $q\in\HH$, then $|q|=1$ and $y=a^{-1}x_0=x_0\bar q$, so $|uy|=|ux_0\bar q|=|ux_0|$ for all $u$; hence $\Stab_{\Sp(n)}(x_0\HH)\subseteq K_Q$.

Conversely, let $a\in K_Q$ and $y=a^{-1}x_0$, a unit vector with $|uy|=|ux_0|$ for all $u\in\spn(n)$. In particular $\mathcal N(y)=\mathcal N(x_0)$. We claim that for any unit $x\in\HH^n$,
\begin{equation}\label{eq:commonkernel}
\bigcap_{u\in\mathcal N(x)}\ker u=x\HH .
\end{equation}
The inclusion $\supseteq$ is clear. For $\subseteq$, let $z\notin x\HH$ and write $z=z_1+z_2$ with $z_1\in x\HH$ and $z_2=z-z_1\neq0$ the component with $\bar z_2^{\,t}x=0$. Put $u=z_2\,i\,\bar z_2^{\,t}$. Then $u\in\spn(n)$: its $(p,q)$ entry is $(z_2)_p\,i\,\overline{(z_2)_q}$, and the $(p,q)$ entry of $\bar u^{\,t}$ is $\overline{u_{qp}}=\overline{(z_2)_q\,i\,\overline{(z_2)_p}}=(z_2)_p(-i)\overline{(z_2)_q}=-u_{pq}$. Moreover $ux=z_2\,i\,(\bar z_2^{\,t}x)=0$, so $u\in\mathcal N(x)$, while $\bar z_2^{\,t}z_1=0$ gives
\[
uz=z_2\,i\,(\bar z_2^{\,t}z)=z_2\,i\,|z_2|^2\neq0 .
\]
Hence $z\notin\bigcap_{u\in\mathcal N(x)}\ker u$, proving \eqref{eq:commonkernel}.

Applying \eqref{eq:commonkernel} to $x=x_0$ and using $\mathcal N(y)=\mathcal N(x_0)$: every $u\in\mathcal N(x_0)$ kills $y$, so $y\in\bigcap_{u\in\mathcal N(x_0)}\ker u=x_0\HH$. Thus $a^{-1}x_0\in x_0\HH$, i.e.\ $a\in\Stab_{\Sp(n)}(x_0\HH)$. Therefore $K_s=\Stab_{\Sp(n)}(x_0\HH)$.

In an $\HH$-orthonormal basis whose first vector is $x_0$, the stabilizer of the line $x_0\HH$ inside $\Sp(n)$ is
\[
\{\diag(q,a'):q\in\Sp(1),\ a'\in\Sp(n-1)\}\cong\Sp(1)\times\Sp(n-1),
\]
which is connected, of dimension $3+(n-1)(2(n-1)+1)=3+(n-1)(2n-1)=2n^2-3n+4$.
\end{proof}

\begin{proposition}\label{prop:positivedeficiency}
Let $n\geq2$, let $x_0\in\HH^n$ be a unit vector, let $s\neq1$, and put $C=\U(n)$ and $K_s=\Stab_{\Sp(n)}(x_0\HH)$. Then
\[
\dim C+\dim K_s-\dim(C\cap K_s)<\dim\Sp(n).
\]
\end{proposition}

\begin{proof}
Since $\Sp(n)$ acts transitively on $\HP^{n-1}$ with stabilizer $K_s$ at the point $x_0\HH$, Standard Fact~\ref{std:transitive} gives $\dim\Sp(n)-\dim K_s=\dim\HP^{n-1}$. The stabilizer of $x_0\HH$ in $C$ is $C\cap K_s$, so $\dim(C\cdot x_0\HH)=\dim C-\dim(C\cap K_s)$. Subtracting,
\[
\dim\Sp(n)-\bigl(\dim C+\dim K_s-\dim(C\cap K_s)\bigr)=\dim\HP^{n-1}-\dim\bigl(C\cdot x_0\HH\bigr),
\]
so it suffices to prove that $\dim(C\cdot x_0\HH)<\dim\HP^{n-1}$.

The orbit $C\cdot x_0\HH$ is a compact embedded submanifold of $\HP^{n-1}$ (Standard Fact~\ref{std:transitive}), hence closed. If it had dimension $\dim\HP^{n-1}$, it would also be open, and $\HP^{n-1}$ being connected, the orbit would be all of $\HP^{n-1}$. It therefore suffices to show that the $C$-orbit of $x_0\HH$ is a \emph{proper} subset of $\HP^{n-1}$.

Consider
\[
F\colon\HP^{n-1}\to\RR,\qquad F\bigl([x]\bigr)=\frac{\bigl|\bar x^{\,t}vx\bigr|^2}{|x|^4}.
\]
It is well defined: replacing $x$ by $x\mu$ with $\mu\in\HH^\times$ replaces $\bar x^{\,t}vx$ by $\bar\mu\,(\bar x^{\,t}vx)\,\mu$, of the same norm, and multiplies $|x|^4$ by $|\mu|^4$. It is continuous, and it is $C$-invariant: for $a\in C=Z_{\Sp(n)}(v)$,
\[
\overline{(ax)}^{\,t}\,v\,(ax)=\bar x^{\,t}\bar a^{\,t}v\,a\,x=\bar x^{\,t}\bar a^{\,t}a\,v\,x=\bar x^{\,t}vx .
\]
Finally, $F$ is nonconstant. On the one hand $F([e_1])=\bigl|\bar e_1^{\,t}(ie_1)\bigr|^2=|i|^2=1$. On the other hand, let $x$ be the unit vector with coordinates $x_1=\tfrac1{\sqrt2}$, $x_2=\tfrac{j}{\sqrt2}$ and $x_p=0$ for $p\geq3$ (possible since $n\geq2$). Then $(vx)_p=i\,x_p$, so
\[
\bar x^{\,t}vx=\sum_p\overline{x_p}\,(i\,x_p)
=\tfrac12\bigl(1\cdot i\cdot 1\bigr)+\tfrac12\bigl(\bar j\cdot i\cdot j\bigr)
=\tfrac12\bigl(i-jij\bigr)=\tfrac12(i-i)=0,
\]
using $\bar j=-j$ and $jij=i$. Hence $F([x])=0$. A continuous $C$-invariant function is constant on each $C$-orbit; since $F$ is nonconstant on $\HP^{n-1}$, no $C$-orbit can be all of $\HP^{n-1}$.
\end{proof}

\begin{proof}[Proof of Theorem~\ref{thm:main}]
\emph{(1)} is Lemma~\ref{lem:posdef}.

\emph{(2)} The generator $e^{2\pi i/N}I_n$ has order exactly $N$: its $l$-th power is $e^{2\pi il/N}I_n$, which equals $I_n$ if and only if $N\mid l$. Hence $\Gamma_{n,N}\cong\ZZ_N$. Left translation by a nontrivial group element has no fixed point, so the action is free; a finite group of isometries acting freely acts properly discontinuously, and the projection is a Riemannian covering.

\emph{(3)} Since $\exp(2\pi v)=e^{2\pi i}I_n=I_n$, every element of $\Gamma_{n,N}$ is $\exp(t_lv)$ for a unique $t_l\in(-\pi,\pi]$ with $t_l\equiv 2\pi l/N \pmod{2\pi}$, $l=0,\dots,N-1$. The identity ($t_l=0$) is a CW-translation trivially. If $N$ is even, the element with $t_l=\pi$ is $\exp(\pi v)=-I_n\in Z(\Sp(n))$; its left translation is centralized by all of $\ell(\Sp(n))$, which is transitive, so it is a CW-translation for every $s>0$ and every $x_0$ by Lemma~\ref{lem:centralizercriterion}.

For the remaining elements, $0<|t_l|<\pi$. Apply Theorem~\ref{thm:persistence} with $G=\Sp(n)\subseteq\U(2n)$, $S=S^{4n-1}=\{x_0\in\HH^n:|x_0|=1\}$ (a compact smooth manifold), $b_{x_0}=\tfrac1nB_{x_0}$ (smooth in $x_0$), $v=iI_n$: hypothesis (P1) holds by Proposition~\ref{prop:CK}, (P2) by Lemma~\ref{lem:geodesic}, and (P3) by Lemma~\ref{lem:P3}; positive definiteness of $\beta+(s-1)b_{x_0}=\tfrac1n\ip{\cdot}{\cdot}_s$ is Lemma~\ref{lem:posdef}. We obtain, for each of the finitely many $t_l\in(-\pi,\pi)\smallsetminus\{0\}$, a threshold $\varepsilon(t_l)>0$ independent of $x_0$. Put $\varepsilon(n,N)=\min_l\varepsilon(t_l)>0$; it depends only on $n$ and $N$.

\emph{(4)} The group $\Sp(n)$ is compact, connected and simply connected, with simple Lie algebra. By Proposition~\ref{prop:Ks}, the group $K_s$ of Corollary~\ref{cor:I0} equals $\Stab_{\Sp(n)}(x_0\HH)$ and is connected; by Lemma~\ref{lem:centralizer}, $C=Z_{\Sp(n)}(\Gamma_{n,N})=\U(n)$; and by Proposition~\ref{prop:positivedeficiency},
\[
\dim C+\dim K_s-\dim(C\cap K_s)<\dim\Sp(n)
\]
for every unit $x_0$ and every $s\neq1$. Proposition~\ref{prop:criterion} gives non-homogeneity of $\Gamma_{n,N}\backslash(\Sp(n),\ip{\cdot}{\cdot}_s)$ for every $s\neq1$.

Finally, for $s\neq1$ with $|s-1|<\varepsilon(n,N)$, the manifold $(\Sp(n),\ip{\cdot}{\cdot}_s)$ is connected, simply connected and homogeneous; $\Gamma_{n,N}$ acts freely by CW-translations by (2) and (3); and the quotient is not homogeneous by (4).
\end{proof}

\begin{remark}\label{rem:N2}
The hypothesis $N\geq3$ is necessary: $\Gamma_{n,2}=\{\pm I_n\}$ is central, so $C=\Sp(n)$ and the quotient is homogeneous for every $s$. The hypothesis $n\geq2$ is necessary as well: on $\spn(1)=\operatorname{Im}\HH$ one has,
for every unit $x_0\in\HH$ and all $u,w$,
\[
B_{x_0}(u,w)=\re\bigl(\overline{ux_0}\,(wx_0)\bigr)=\re\bigl(\bar x_0(\bar uw)x_0\bigr)
=\re(\bar uw)=\ipbi{u}{w},
\]
so $\ip{\cdot}{\cdot}_s=s\,\ipbi{\cdot}{\cdot}$ is bi-invariant for every $s>0$.
\end{remark}

\section{The construction on \texorpdfstring{$\SU(2k)$}{SU(2k)}}\label{sec:su}

Fix $k\geq2$ and set $m=2k$, $v=i\diag(I_k,-I_k)\in\su(2k)$, and, for a unit $x_0\in\CC^{2k}$,
\[
Q_{x_0}(u)=|ux_0|^2,\qquad
B_{x_0}(u,w)=\re\bigl(\overline{(ux_0)}^{\,t}(wx_0)\bigr),
\]
\[
\ip{u}{w}_s=\ipbi{u}{w}+(s-1)B_{x_0}(u,w).
\]
Here $\ipbi{v}{v}=\re\tr(\bar v^{\,t}v)=\tr(I_{2k})=2k$, so with $\beta=\tfrac1{2k}\ipbi{\cdot}{\cdot}$ we have $\beta(v,v)=1$; also $v$ has eigenvalues $\pm\sqrt{-1}$, each of multiplicity $k$, so $\opnorm v=1$. We apply Section~\ref{sec:persistence} to $\tfrac1{2k}\ip{\cdot}{\cdot}_s=\beta+(s-1)b_{x_0}$ with $b_{x_0}=\tfrac1{2k}B_{x_0}$, smooth on $S=S^{4k-1}$. Write $x_0=(x_0^+,x_0^-)$ with $x_0^\pm\in\CC^k$ the components in the $\pm\sqrt{-1}$ eigenspaces $E_\pm$ of $v$, and $\mathcal N(x)=\{u\in\su(2k):ux=0\}$.

\begin{lemma}\label{lem:suadjust}
If $X,Y\in\mathfrak{gl}(2k,\CC)$ satisfy $Y=UXU^{-1}$ for some $U\in\U(2k)$, then $Y=U'XU'^{-1}$ for some $U'\in\SU(2k)$.
\end{lemma}

\begin{proof}
Write $\det U=e^{i\varphi}$ and set $U'=e^{-i\varphi/(2k)}U$. Then $\det U'=e^{-i\varphi}\det U=1$, and conjugation by a scalar multiple of $U$ coincides with conjugation by $U$.
\end{proof}

\begin{lemma}\label{lem:posdefSU}
For every unit $x_0\in\CC^{2k}$ and every $s>0$ the form $\ip{\cdot}{\cdot}_s$ is a positive-definite inner product on $\su(2k)$, and it is $\Ad(\SU(2k))$-invariant if and only if $s=1$.
\end{lemma}

\begin{proof}
In a unitary basis with first vector $x_0$ we get $Q_{x_0}(u)=\sum_p|u_{p1}|^2\leq\ipbi{u}{u}$, so $\ip{u}{u}_s\geq\min(1,s)\ipbi{u}{u}>0$ for $u\neq0$.

At $s=1$ the form is $\ipbi{\cdot}{\cdot}$, which is $\Ad$-invariant. If $\ip{\cdot}{\cdot}_s$ is $\Ad$-invariant for some $s\neq1$, then $B_{x_0}$ is an $\Ad$-invariant symmetric bilinear form on the simple algebra $\su(2k)$, hence $B_{x_0}=\lambda\ipbi{\cdot}{\cdot}$ by Lemma~\ref{lem:invform}. Since $B_{x_0}(v,v)=Q_{x_0}(v)=|vx_0|^2=|x_0|^2=1\neq0$, we get $\lambda\neq0$ and $B_{x_0}$ nondegenerate. But $B_{x_0}$ vanishes on $\mathcal N(x_0)\cong\su(2k-1)\neq0$ (here $2k-1\geq3$), a contradiction.
\end{proof}

\begin{proposition}\label{prop:CKSU}
For every $g\in\SU(2k)$, every unit $x_0\in\CC^{2k}$ and every $s>0$, the element $w=\Ad(g)v$ satisfies $w^2=-I_{2k}$, $Q_{x_0}(w)=1$, $\ipbi{w}{w}=2k$ and $\ip{w}{w}_s=2k+(s-1)$. Hence (P1) holds with $\lambda_{s,x_0}^2=1+\tfrac{s-1}{2k}>0$.
\end{proposition}

\begin{proof}
$v^2=-I_{2k}$, so $w^2=-I_{2k}$; and $\bar w^{\,t}=-w$ gives
$Q_{x_0}(w)=\bar x_0^{\,t}\bar w^{\,t}wx_0=-\bar x_0^{\,t}w^2x_0=|x_0|^2=1$.
The rest is as in Proposition~\ref{prop:CK}.
\end{proof}

\begin{lemma}\label{lem:P3SU}
Let $\tau=\begin{psmallmatrix}0&I_k\\-I_k&0\end{psmallmatrix}$. Then $\tau\in\SU(2k)$ and $\Ad(\tau)v=-v$; in particular (P3) holds.
\end{lemma}

\begin{proof}
$\tau$ is unitary, and $\det\tau=(-1)^{k^2}\det(I_k)\det(-I_k)=(-1)^{k^2+k}=(-1)^{k(k+1)}=1$, so $\tau\in\SU(2k)$. A direct computation gives $\tau\diag(A,B)\tau^{-1}=\diag(B,A)$; applying this to $v=i\diag(I_k,-I_k)$ yields $\Ad(\tau)v=i\diag(-I_k,I_k)=-v$.
\end{proof}

\begin{lemma}\label{lem:geodesicSU}
Equip $\SU(2k)$ with $\beta=\tfrac1{2k}\ipbi{\cdot}{\cdot}$ and let $t_0\in(0,\pi)$. Then $c(t)=\exp(tv)$, $t\in[0,t_0]$, is the unique minimizing unit-speed $\beta$-geodesic from $e$ to $\exp(t_0v)=\diag(e^{it_0}I_k,e^{-it_0}I_k)$, and $d_\beta=t_0$. Thus (P2) holds.
\end{lemma}

\begin{proof}
By Lemma~\ref{lem:biinvexp} every unit-speed $\beta$-geodesic from $e$ is $c_1(t)=\exp(t\xi)$ with $\beta(\xi,\xi)=1$; suppose $c_1$ reaches the endpoint at time $t_1>0$. Diagonalizing the skew-Hermitian $\xi$ by a unitary matrix and using Lemma~\ref{lem:suadjust}, write $\xi=g_1\diag(ia_1,\dots,ia_{2k})g_1^{-1}$ with $g_1\in\SU(2k)$, $a_p\in\RR$, $\sum_pa_p=0$ and $\tfrac1{2k}\sum_pa_p^2=1$.

The endpoint $\exp(t_0v)$ has eigenvalues $e^{\pm\sqrt{-1}t_0}$, each of multiplicity $k$, and these are distinct because $t_0\in(0,\pi)$. Comparing spectra in $\exp(t_1\xi)=\exp(t_0v)$ gives $a_pt_1\in\pm t_0+2\pi\ZZ$ for each $p$. As $0<t_0<\pi$, the element of smallest absolute value in $\pm t_0+2\pi\ZZ$ is $\pm t_0$, so $|a_p|t_1\geq t_0$. Hence
\[
t_1^2=\tfrac1{2k}\sum_p a_p^2t_1^2\geq t_0^2,
\]
so $t_1\geq t_0$ and $d_\beta=t_0$, attained by $c$.

Suppose $t_1=t_0$. Then $|a_p|\geq1$ for all $p$, and $\tfrac1{2k}\sum a_p^2=1$ forces $|a_p|=1$; tracelessness then forces exactly $k$ values $+1$ and $k$ values $-1$. Thus $\diag(ia_1,\dots,ia_{2k})=P\,v\,P^{-1}$ for a permutation matrix $P\in\U(2k)$, so $\xi$ is $\U(2k)$-conjugate to $v$, hence $\SU(2k)$-conjugate to $v$ by Lemma~\ref{lem:suadjust}: $\xi=\Ad(h)v$ with $h\in\SU(2k)$. The endpoint condition gives
\[
\exp(t_0v)=\exp\bigl(t_0\Ad(h)v\bigr)=h\exp(t_0v)h^{-1},
\]
so $h$ preserves the two distinct eigenspaces $E_\pm$ of $\exp(t_0v)$, which are exactly the eigenspaces of $v$; hence $h$ commutes with $v$ and $\xi=v$, i.e.\ $c_1=c$.
\end{proof}

\begin{lemma}\label{lem:centralizerSU}
For $t_0$ with $\sin t_0\neq0$ and $\gamma=\exp(t_0v)$,
\[
C:=Z_{\SU(2k)}(\gamma)=Z_{\SU(2k)}(v)=\mathrm S\bigl(\U(k)\times\U(k)\bigr),\qquad \dim C=2k^2-1 .
\]
In particular $Z_{\SU(2k)}(\Gamma_{k,N})=C$ for $N\geq3$, and $\exp(\tfrac{2\pi}{N}v)$ is not central.
\end{lemma}

\begin{proof}
$\gamma=\diag(e^{it_0}I_k,e^{-it_0}I_k)$ has exactly two distinct eigenvalues $e^{\pm it_0}$, with eigenspaces $E_\pm$; commuting with $\gamma$ means preserving $E_+$ and $E_-$, i.e.\ being block-diagonal, which is also exactly the condition for commuting with $v$. Inside $\SU(2k)$ this is
\[
\{\diag(P,R):P,R\in\U(k),\ \det P\det R=1\}=\mathrm S(\U(k)\times\U(k)),
\]
of dimension $k^2+k^2-1=2k^2-1$. The centre of $\SU(2k)$ consists of scalars; $\exp(\tfrac{2\pi}{N}v)$ is scalar only if $\sin\tfrac{2\pi}{N}=0$, which fails for $N\geq3$. Since $\Gamma_{k,N}$ is generated by $\exp(\tfrac{2\pi}{N}v)$, the last assertion follows.
\end{proof}

\begin{proposition}\label{prop:KsSU}
Let $x_0\in\CC^{2k}$ be a unit vector and $s\neq1$. Then
\[
K_s:=\{a\in\SU(2k):\Ad(a)\ \text{preserves}\ \ip{\cdot}{\cdot}_s\}
\]
is independent of $s\neq1$ and equals $\Stab_{\SU(2k)}([x_0])=\mathrm S\bigl(\U(1)\times\U(2k-1)\bigr)\cong\U(2k-1)$, which is connected of dimension $(2k-1)^2$.
\end{proposition}

\begin{proof}
As in Proposition~\ref{prop:Ks}, $K_s=K_Q$, the stabilizer of the function $Q_{x_0}$, and $Q_{x_0}\circ\Ad(a)=Q_{y}$ with $y=a^{-1}x_0$. If $ax_0=x_0\lambda$ with $|\lambda|=1$, then $|uy|=|ux_0|$ for all $u$, so $\Stab([x_0])\subseteq K_Q$.

Conversely let $a\in K_Q$ and $y=a^{-1}x_0$; then $\mathcal N(y)=\mathcal N(x_0)$. We claim that for every unit $x\in\CC^{2k}$,
\begin{equation}\label{eq:commonkernelSU}
\bigcap_{u\in\mathcal N(x)}\ker u=x\,\CC .
\end{equation}
Again $\supseteq$ is clear. Let $z\notin x\CC$ and write $z=z_1+z_2$ with $z_1\in x\CC$ and $0\neq z_2\perp x$. Since $2k\geq4$, we may choose a unit vector $w\in\CC^{2k}$ orthogonal to both $x$ and $z_2$. Put
\[
u=w\,\bar z_2^{\,t}-z_2\,\bar w^{\,t}.
\]
Then $\bar u^{\,t}=z_2\bar w^{\,t}-w\bar z_2^{\,t}=-u$, and $\tr u=\bar z_2^{\,t}w-\bar w^{\,t}z_2=0$, so $u\in\su(2k)$. Also $ux=w(\bar z_2^{\,t}x)-z_2(\bar w^{\,t}x)=0$, so $u\in\mathcal N(x)$, while
\[
uz=w(\bar z_2^{\,t}z)-z_2(\bar w^{\,t}z)=w\,|z_2|^2-0\neq0,
\]
using $\bar z_2^{\,t}z_1=0$, $\bar w^{\,t}z_1=0$ and $\bar w^{\,t}z_2=0$. This proves \eqref{eq:commonkernelSU}.

Hence $y\in\bigcap_{u\in\mathcal N(x_0)}\ker u=x_0\CC$, i.e.\ $a\in\Stab_{\SU(2k)}([x_0])$. In a unitary basis with first vector $x_0$ this stabilizer is $\mathrm S(\U(1)\times\U(2k-1))$, which is isomorphic to $\U(2k-1)$ via $A\mapsto\diag\bigl((\det A)^{-1},A\bigr)$, hence connected, of dimension $(2k-1)^2$. (Equivalently, $\dim K_s=\dim\SU(2k)-\dim\CP^{2k-1}=(4k^2-1)-(4k-2)=(2k-1)^2$.)
\end{proof}

\begin{proposition}\label{prop:positivedeficiencySU}
Let $k\geq2$, let $x_0\in\CC^{2k}$ be a unit vector and $s\neq1$, and put $C=\mathrm S(\U(k)\times\U(k))$, $K_s=\Stab_{\SU(2k)}([x_0])$. Then
\[
\dim C+\dim K_s-\dim(C\cap K_s)<\dim\SU(2k).
\]
\end{proposition}

\begin{proof}
As in Proposition~\ref{prop:positivedeficiency}, the difference equals $\dim\CP^{2k-1}-\dim(C\cdot[x_0])$, and it suffices to show that the $C$-orbit of $[x_0]$ is proper in $\CP^{2k-1}$ (a compact orbit of full dimension would be open and closed, hence everything, by connectedness of $\CP^{2k-1}$).

Consider $F([x])=\bigl|\bar x^{\,t}vx\bigr|^2/|x|^4$ on $\CP^{2k-1}$. Writing $x=(x^+,x^-)$ we get $\bar x^{\,t}vx=i\bigl(|x^+|^2-|x^-|^2\bigr)$, so
\[
F([x])=\frac{\bigl(|x^+|^2-|x^-|^2\bigr)^2}{|x|^4},
\]
which is well defined on $\CP^{2k-1}$ and continuous. It is $C$-invariant: each $a=\diag(P,R)\in C$ is unitary and commutes with $v$, so $\overline{(ax)}^{\,t}v(ax)=\bar x^{\,t}\bar a^{\,t}av x=\bar x^{\,t}vx$. It is nonconstant: $F([e_1])=1$ while $F\bigl([(e_1+e_{k+1})/\sqrt2]\bigr)=0$. Hence no $C$-orbit is all of $\CP^{2k-1}$.
\end{proof}

\begin{proof}[Proof of Theorem~\ref{thm:mainSU}]
\emph{(1)} is Lemma~\ref{lem:posdefSU}.

\emph{(2)} The generator is $\exp(\tfrac{2\pi}{N}v)=\diag\bigl(e^{2\pi i/N}I_k,\,e^{-2\pi i/N}I_k\bigr)$, which lies in $\SU(2k)$ (its determinant is $e^{2\pi ik/N}e^{-2\pi ik/N}=1$) and whose $l$-th power is the identity if and only if $N\mid l$; so $\Gamma_{k,N}\cong\ZZ_N$ and the action is free and properly discontinuous, with Riemannian covering projection.

\emph{(3)} Since $\exp(2\pi v)=I_{2k}$, the elements of $\Gamma_{k,N}$ are $\exp(t_lv)$ with $t_l\in(-\pi,\pi]$. The identity is trivial. If $N$ is even, the element with $t_l=\pi$ is $\exp(\pi v)=\diag(-I_k,-I_k)=-I_{2k}$, which is central in $\SU(2k)$; by Lemma~\ref{lem:centralizercriterion} its left translation is a CW-translation for every $s>0$ and every $x_0$. For the remaining $t_l$ we have $0<|t_l|<\pi$, and Theorem~\ref{thm:persistence} applies with $G=\SU(2k)$, $S=S^{4k-1}$, $b_{x_0}=\tfrac1{2k}B_{x_0}$ and $v$ as above: (P1) by Proposition~\ref{prop:CKSU}, (P2) by Lemma~\ref{lem:geodesicSU}, (P3) by Lemma~\ref{lem:P3SU}, positive definiteness by Lemma~\ref{lem:posdefSU}. Setting $\varepsilon(k,N)=\min_l\varepsilon(t_l)>0$ gives a threshold independent of $x_0$.

\emph{(4)} The group $\SU(2k)$ is compact, connected and simply connected, with simple Lie algebra. By Proposition~\ref{prop:KsSU}, $K_s=\Stab_{\SU(2k)}([x_0])$ is connected; by Lemma~\ref{lem:centralizerSU}, $C=Z_{\SU(2k)}(\Gamma_{k,N})=\mathrm S(\U(k)\times\U(k))$; and by Proposition~\ref{prop:positivedeficiencySU} the strict inequality of Proposition~\ref{prop:criterion} holds for every $x_0$ and every $s\neq1$. Hence the quotient is not homogeneous for every $s\neq1$.

The conclusion is assembled exactly as in Theorem~\ref{thm:main}.
\end{proof}

\begin{remark}\label{rem:k1N2SU}
Both hypotheses are necessary. For $k=1$ one has $Q_{x_0}=\tfrac12\ipbi{\cdot}{\cdot}$ on $\su(2)$ for every unit $x_0$, so $\ip{\cdot}{\cdot}_s$ is bi-invariant for every $s$ and all quotients are homogeneous, in accordance with the conjecture holding on $S^3=\SU(2)$ \cite{Wolf1961,Wolf1962}; this is also where the choice of $w$ in Proposition~\ref{prop:KsSU} requires $2k\geq4$. For $N=2$, $\Gamma_{k,2}=\{\pm I_{2k}\}$ is central and the quotient is homogeneous.
\end{remark}

\section{The deficiency of the centralizing orbit}\label{sec:orbits}

The proofs of Theorems~\ref{thm:main} and~\ref{thm:mainSU} require only the strict inequality of Propositions~\ref{prop:positivedeficiency} and~\ref{prop:positivedeficiencySU}. In this section we compute the amount by which it is strict. Define the \emph{deficiency}
\[
\delta=\dim G-\bigl(\dim C+\dim K_s-\dim(C\cap K_s)\bigr)
=\dim\bigl(G/K_s\bigr)-\dim\bigl(C\cdot[x_0]\bigr),
\]
the codimension of the orbit of the base point under the centralizing group. Nothing in this section is used elsewhere.

\subsection{The symplectic case}

Decompose $\HH^n=\CC^n\oplus\CC^nj$ and write $x_0=p+qj$ with $p,q\in\CC^n$. Let
\[
X=[\,p\ \ q\,]\in\CC^{n\times2},
\]
and let $a\geq b\geq0$ be the singular values of $X$, so that $a^2+b^2=|p|^2+|q|^2=|x_0|^2=1$.

\begin{lemma}\label{lem:svdinvariant}
Let $\mu=\mu_1+\mu_2j\in\Sp(1)$ and $U\in\U(n)=C$. Then:
\begin{enumerate}
\item $x_0\mu$ corresponds to $XM_\mu$, where $M_\mu=\begin{psmallmatrix}\mu_1&\mu_2\\-\bar\mu_2&\bar\mu_1\end{psmallmatrix}\in\SU(2)$; the quaternionic line $x_0\HH$, and hence $K_s$, are unchanged;
\item $Ux_0$ corresponds to $UX$, and $K_s(Ux_0)=U\,K_s(x_0)\,U^{-1}$, so $C\cap K_s$ is replaced by $U(C\cap K_s)U^{-1}$.
\end{enumerate}
In particular the isomorphism type and the dimension of $C\cap K_s$, and hence $\delta$, depend only on the singular values $a\geq b$.
\end{lemma}

\begin{proof}
(1) Using $jz=\bar zj$ and $j^2=-1$,
\[
x_0\mu=(p+qj)(\mu_1+\mu_2j)=p\mu_1+p\mu_2j+qj\mu_1+qj\mu_2j
=(p\mu_1-q\bar\mu_2)+(p\mu_2+q\bar\mu_1)j,
\]
which is exactly the pair of columns of $XM_\mu$. That $M_\mu\in\SU(2)$ is immediate from $|\mu_1|^2+|\mu_2|^2=1$. Since $x_0\mu$ spans the same quaternionic line as $x_0$, the stabilizer $K_s=\Stab(x_0\HH)$ is unchanged.

(2) $U(p+qj)=Up+(Uq)j$ because $U$ has complex entries and $Uqj=(Uq)j$. The stabilizer identity is immediate from $\Stab(Ux_0\HH)=U\Stab(x_0\HH)U^{-1}$, and $U\in C$ gives $C\cap UK_sU^{-1}=U(C\cap K_s)U^{-1}$.

For the last assertion, note first that $\mu\mapsto M_\mu$ is a bijection from $\Sp(1)$ onto $\SU(2)$. Take a singular value decomposition $X=U_0\Sigma V_0^{*}$ with $U_0\in\U(n)$, $V_0\in\U(2)$, and $\Sigma\in\RR^{n\times2}$ having $\Sigma_{11}=a$, $\Sigma_{22}=b$ and all other entries $0$ (here $n\geq2$). Write $\det V_0=e^{i\varphi}$ and put $\lambda=e^{i\varphi/2}$, $M=\lambda^{-1}V_0\in\SU(2)$, so $M=M_\mu$ for a unique $\mu\in\Sp(1)$. Then
\[
X M_\mu=\lambda^{-1}XV_0=\lambda^{-1}U_0\Sigma=\bigl(\lambda^{-1}U_0\bigr)\Sigma,
\]
so applying (1) with this $\mu$ and then (2) with $U=(\lambda^{-1}U_0)^{-1}\in\U(n)$ we may assume $X=\Sigma$, i.e.\ $p=ae_1$ and $q=be_2$. Neither operation changes the isomorphism type or the dimension of $C\cap K_s$, whence the claim.
\end{proof}

\begin{proposition}\label{prop:orbittypes}
Let $n\geq2$, $x_0$ a unit vector with data $(a,b)$ as above, $C=\U(n)$, $K_s=\Stab_{\Sp(n)}(x_0\HH)$. Then, with $\U(0)=\{e\}$:
\begin{enumerate}
\item if $b=0$: $C\cap K_s\cong\U(1)\times\U(n-1)$, $\dim(C\cap K_s)=n^2-2n+2$ and $\delta=2n-2$;
\item if $a=b=\tfrac1{\sqrt2}$: $C\cap K_s\cong\SU(2)\times\U(n-2)$, $\dim(C\cap K_s)=n^2-4n+7$ and $\delta=3$;
\item if $0<b<a$: $C\cap K_s\cong\U(1)\times\U(n-2)$, $\dim(C\cap K_s)=n^2-4n+5$ and $\delta=1$.
\end{enumerate}
In all cases $\delta\geq1$, in accordance with Proposition~\ref{prop:positivedeficiency}.
\end{proposition}

\begin{proof}
By Lemma~\ref{lem:svdinvariant} we may assume $p=ae_1$, $q=be_2$. An element $A\in C=\U(n)$ preserves the splitting $\HH^n=\CC^n\oplus\CC^nj$ and acts by $A(p+qj)=Ap+(Aq)j$. By Proposition~\ref{prop:Ks}, $A\in C\cap K_s$ if and only if $Ax_0=x_0\mu$ for some $\mu=\mu_1+\mu_2j\in\Sp(1)$, which by the computation in Lemma~\ref{lem:svdinvariant}(1) reads
\begin{equation}\label{eq:CKblockSp}
Ap=p\mu_1-q\bar\mu_2,\qquad Aq=q\bar\mu_1+p\mu_2 .
\end{equation}

\emph{Case (1): $b=0$.} Then $q=0$, $p=e_1$ (as $a=1$), and \eqref{eq:CKblockSp} becomes $Ae_1=e_1\mu_1$ and $0=e_1\mu_2$, forcing $\mu_2=0$ and $Ae_1\in e_1\CC$. Thus $C\cap K_s$ is the stabilizer in $\U(n)$ of the complex line $[e_1]$, namely $\U(1)\times\U(n-1)$, of dimension $1+(n-1)^2=n^2-2n+2$. (Conversely every such $A$ satisfies \eqref{eq:CKblockSp} with $\mu=\mu_1$ of modulus one.)

\emph{Cases (2) and (3): $b>0$.} With $p=ae_1$, $q=be_2$ and $a,b>0$, \eqref{eq:CKblockSp} reads
\[
Ae_1=e_1\mu_1-\tfrac{b}{a}\,e_2\bar\mu_2,\qquad Ae_2=e_2\bar\mu_1+\tfrac{a}{b}\,e_1\mu_2 .
\]
Both right-hand sides lie in $W:=\mathrm{span}_\CC(e_1,e_2)$, so $A(W)\subseteq W$; as $A$ is unitary and $\dim W=2$, $A(W)=W$ and $A(W^\perp)=W^\perp$. The restriction $A|_{W^\perp}$ is subject to no condition, contributing a factor $\U(n-2)$. Write
\[
A|_W=\begin{psmallmatrix}\alpha&\gamma\\ \zeta&\eta\end{psmallmatrix}\in\U(2).
\]
Matching coefficients gives $\alpha=\mu_1$, $\zeta=-\tfrac{b}{a}\bar\mu_2$, $\eta=\bar\mu_1$, $\gamma=\tfrac{a}{b}\mu_2$; hence
\[
\eta=\bar\alpha,\qquad \zeta=-\tfrac{b^2}{a^2}\,\bar\gamma .
\]
Unitarity of $A|_W$ gives $|\alpha|^2+|\zeta|^2=1$, $|\gamma|^2+|\eta|^2=1$ and $\alpha\bar\gamma+\zeta\bar\eta=0$; substituting,
\[
|\alpha|^2+\tfrac{b^4}{a^4}|\gamma|^2=1,\qquad |\alpha|^2+|\gamma|^2=1,\qquad
\alpha\bar\gamma\Bigl(1-\tfrac{b^2}{a^2}\Bigr)=0 .
\]

If $a=b$ (equivalently $a=b=\tfrac1{\sqrt2}$, by $a^2+b^2=1$), the three conditions reduce to $\eta=\bar\alpha$, $\zeta=-\bar\gamma$ and $|\alpha|^2+|\gamma|^2=1$, i.e.
\[
A|_W=\begin{psmallmatrix}\alpha&\gamma\\ -\bar\gamma&\bar\alpha\end{psmallmatrix}\in\SU(2),
\]
and conversely every such matrix arises, with $\mu=\alpha+\gamma j\in\Sp(1)$. Hence $C\cap K_s\cong\SU(2)\times\U(n-2)$, of dimension $3+(n-2)^2=n^2-4n+7$.

If $a\neq b$ (case (3)), the third condition gives $\alpha\bar\gamma=0$. If $\alpha=0$, then $|\gamma|=1$ and the first condition gives $b^4/a^4=1$, i.e.\ $a=b$, excluded. Hence $\gamma=0$, so $\zeta=0$, $|\alpha|=1$ and $\eta=\bar\alpha$; that is, $A|_W=\diag(\alpha,\bar\alpha)$ with $|\alpha|=1$, and conversely each such matrix occurs (with $\mu=\alpha$). Hence $C\cap K_s\cong\U(1)\times\U(n-2)$, of dimension $1+(n-2)^2=n^2-4n+5$.

\emph{Deficiencies.} With $\dim\Sp(n)=2n^2+n$, $\dim C=n^2$ and $\dim K_s=2n^2-3n+4$,
\[
\delta=\dim\Sp(n)-\dim C-\dim K_s+\dim(C\cap K_s)=\dim(C\cap K_s)-(n-2)^2 .
\]
Substituting the three values gives $\delta=2n-2$, $3$ and $1$ respectively; each is at least $1$ for $n\geq2$.
\end{proof}

\begin{remark}\label{rem:generic}
All three types occur. The locus $\{0<b<a\}$ is open in the unit sphere, because the singular values depend continuously on $X$; and it is dense, because any $X\in\CC^{n\times2}$ can be perturbed arbitrarily little so as to have rank two and two distinct singular values, and rescaling $X$ by a positive factor (to restore $|x_0|=1$) multiplies both singular values by that factor and so preserves $0<b<a$. Thus case~(3) is the generic type and cases~(1) and~(2) are degenerate. Note also that case~(2) is \emph{not} the condition $|p|=|q|$ but the stronger condition $X^*X=\tfrac12I_2$: for instance $p=\tfrac1{\sqrt2}e_1$ and $q=\tfrac1{\sqrt2}(\cos\theta\,e_1+\sin\theta\,e_2)$ with $0<\theta<\tfrac\pi2$ satisfies $|p|=|q|$, but the singular values of $[\,p\ q\,]$ are $\sqrt{(1\pm\cos\theta)/2}$, which are distinct; such an $x_0$ lies in case~(3), with $\delta=1$.
\end{remark}

\subsection{The unitary case}

\begin{proposition}\label{prop:orbittypesSU}
Let $k\geq2$, $C=\mathrm S(\U(k)\times\U(k))$, $K_s=\Stab_{\SU(2k)}([x_0])$, and write $x_0=(x_0^+,x_0^-)$. Then:
\begin{enumerate}
\item if $x_0^-=0$ or $x_0^+=0$: $C\cap K_s\cong\mathrm S\bigl(\U(1)\times\U(k-1)\times\U(k)\bigr)$, of dimension $2k^2-2k+1$, and $\delta=2k$;
\item if $x_0^+\neq0$ and $x_0^-\neq0$:
\[
C\cap K_s\cong\bigl\{(z,P',R')\in\U(1)\times\U(k-1)\times\U(k-1):\ z^2\det P'\det R'=1\bigr\},
\]
of dimension $2k^2-4k+2$, and $\delta=1$.
\end{enumerate}
In both cases $\delta\geq1$, in accordance with Proposition~\ref{prop:positivedeficiencySU}.
\end{proposition}

\begin{proof}
Let $a=\diag(P,R)\in C$, so $ax_0=(Px_0^+,Rx_0^-)$. By Proposition~\ref{prop:KsSU}, $a\in K_s$ if and only if $ax_0=x_0\lambda$ for some $\lambda\in\U(1)$, i.e.
\[
Px_0^+=\lambda\,x_0^+\quad\text{and}\quad Rx_0^-=\lambda\,x_0^-,\qquad\text{with the \emph{same} }\lambda .
\]

\emph{(1)} Suppose $x_0^-=0$ (the case $x_0^+=0$ is symmetric). The second equation is vacuous, so $R\in\U(k)$ is arbitrary and $\lambda$ is unconstrained, while $P$ must fix the complex line $[x_0^+]$, i.e.\ lie in $\U(1)\times\U(k-1)$ in a unitary basis of $\CC^k$ with first vector $x_0^+/|x_0^+|$. Together with $\det P\det R=1$, this is $\mathrm S(\U(1)\times\U(k-1)\times\U(k))$, of dimension
\[
1+(k-1)^2+k^2-1=2k^2-2k+1 .
\]

\emph{(2)} Suppose both components are nonzero. Choose unitary bases of the two copies of $\CC^k$ whose first vectors are $x_0^+/|x_0^+|$ and $x_0^-/|x_0^-|$. The equations say $P=\diag(\lambda,P')$ and $R=\diag(\lambda,R')$ with the same $\lambda\in\U(1)$ and $P',R'\in\U(k-1)$, subject to
\[
\det P\det R=\lambda^2\det P'\det R'=1 .
\]
This is the group displayed in the statement, of dimension $1+2(k-1)^2-1=2k^2-4k+2$.

\emph{Deficiencies.} With $\dim\SU(2k)=4k^2-1$, $\dim C=2k^2-1$ and $\dim K_s=(2k-1)^2$,
\[
\delta=(4k^2-1)-(2k^2-1)-(2k-1)^2+\dim(C\cap K_s)=\dim(C\cap K_s)-(2k^2-4k+1),
\]
which gives $\delta=2k$ in case (1) and $\delta=1$ in case (2). Both are at least $1$ for $k\geq2$.
\end{proof}

\end{document}